\documentclass[12pt,a4paper]{amsart}

\usepackage[T1]{fontenc}
\usepackage[utf8]{inputenc}
\usepackage{lmodern}
\usepackage[margin=2.2cm, marginparwidth=2.4cm]{geometry}
\usepackage{amsmath,amssymb,amsthm,mathtools}
\usepackage{microtype}
\usepackage{xcolor}
\usepackage{enumitem}
\usepackage{hyperref}

\hypersetup{
  colorlinks=true,
  linkcolor=blue!55!black,
  citecolor=blue!55!black,
  urlcolor=blue!55!black,
  pdftitle={Relative entropy and Wasserstein contraction for Langevin transition laws}
}
\allowdisplaybreaks[2]
\numberwithin{equation}{section}

\newtheorem{theorem}{Theorem}[section]
\newtheorem{proposition}[theorem]{Proposition}
\newtheorem{lemma}[theorem]{Lemma}
\newtheorem{corollary}[theorem]{Corollary}
\theoremstyle{remark}
\newtheorem{remark}[theorem]{Remark}
\newtheorem{assumption}[theorem]{Assumption}

\newcommand{\R}{\mathbb R}
\newcommand{\E}{\mathbb E}
\newcommand{\Pp}{\mathbb P}
\newcommand{\Qq}{\mathbb Q}
\newcommand{\dd}{\,\mathrm d}
\newcommand{\Id}{I_d}
\newcommand{\Var}{\operatorname{Var}}
\newcommand{\CP}{C_{\mathrm P}}
\newcommand{\Ent}{\operatorname{Ent}}
\newcommand{\CLS}{C_{\mathrm{LS}}}
\newcommand{\Lip}{\operatorname{Lip}}

\newcommand{\cL}{\mathcal L}
\newcommand{\cP}{\mathcal P}

\newcommand{\ip}[2]{\left\langle #1,#2\right\rangle}
\DeclareMathOperator{\arcsinh}{arcsinh}
\usepackage{todonotes}

\title{Uniform functional inequalities, Wasserstein and entropic contraction for Langevin diffusion without global dissipativity}
\author{Yulong Lu}
\address{Address: 206 Church St. SE, School of Mathematics, University of Minnesota, Minneapolis, MN 55455, USA.}
\email{yulonglu@umn.edu}

\date{}
\begin{document}

\begin{abstract}
We study the overdamped Langevin diffusion on $\R^d$ whose potential is uniformly semiconvex and whose drift need not be globally dissipative but is dissipative for sufficiently separated pairs of points. At every fixed positive temperature, we prove that its transition laws satisfy dimension-free Poincar\'e and log-Sobolev inequalities
with constants uniform in time and starting point. A key ingredient of our proof is a coupling of the target Langevin diffusion with a reference Langevin diffusion driven by a strongly convex potential, under which the distance between the two processes remains uniformly bounded. Combining this coupling with quantitative comparisons of the target transition laws from different starting points, we transfer the uniform Poincar\'e and log-Sobolev inequalities from the reference diffusion to the target diffusion.
Using a hypercontractivity estimate implied by the uniform log-Sobolev inequality, we establish exponentially decaying reverse transport inequalities for relative entropy and R\'enyi entropy of every order $\alpha>1$
between transition laws, with quadratic dependence on the distance between initial points. We also show that the transition laws satisfy a uniform Gaussian-type isoperimetric inequality. Combining this inequality with the R\'enyi entropy estimates, we obtain an exponentially decaying $L^1$ gradient estimate for the Langevin semigroup. By Kuwada's duality, this yields exponential contraction in $W_p$
for every $1\leq p\leq\infty$, with a common prefactor
and rate independent of both $p$ and the dimension $d$.

\end{abstract}
\maketitle

\section{Introduction}

\subsection{Background and literature}
Consider the overdamped Langevin diffusion in $\R^d$ defined
by the following stochastic differential equation (SDE):
\begin{equation}\label{eq:sde0}
  \dd X_t=-\nabla U(X_t)\dd t+\sqrt 2\dd B_t,
  \qquad X_0=x,
\end{equation}
where $(B_t)_{t\geq 0}$ is a $d$-dimensional Brownian motion
and $U:\R^d\rightarrow \R$ is semiconvex and is only dissipative at large separations. Under such an assumption on $U$, the Langevin diffusion has
a unique global strong solution, that is non-explosive for any initial condition.
Moreover, the SDE \eqref{eq:sde0} admits a unique invariant probability measure
$\mu \propto e^{-U}$ and that its time marginals converge exponentially fast to $\mu$.
Denote by $P_t$ the Markov semigroup of \eqref{eq:sde0}.
The major goal of this paper is to establish long-time exponential contractive estimates of $P_t$.
Specifically, we seek a positive function $c(t)$ that decays exponentially as $t\to\infty$ such that, for all $x,y\in\R^d$ and $t>0$,
\begin{equation}\label{eq:contract}
  D(\delta_x P_t, \delta_y P_t) \leq c(t) \|x-y\|,
\end{equation}
where $D$ is a measure of discrepancy between probability measures and $c(t)$
is a positive function that decays exponentially to zero when $t\rightarrow \infty$. Here we primarily consider $D$ defined by either a $p$-Wasserstein distance $W_p$
or the square root of the R\'enyi entropy of order $\alpha$,
with $\alpha=1$ corresponding to relative entropy. In the latter case, the resulting contraction estimate is also called a
{\em reverse transport inequality}~\cite{bobkov2001hypercontractivity,wang2010harnack,altschuler2024shifted,lu2025long}.

The contraction estimate for two evolving laws quantifies how perturbations
at initial conditions propagate through the Langevin dynamics. In particular, exponential contraction in $W_2$,
extended to general initial laws in $\mathcal P_2(\R^d)$, implies the existence
and uniqueness of an invariant probability measure in $\mathcal P_2(\R^d)$
by the Banach fixed-point theorem. Taking one of the initial laws to be the invariant measure
then yields a quantitative estimate for convergence to equilibrium. Moreover, the contraction estimate plays an important role
in the numerical discretization analysis of Langevin dynamics
and convergence guarantee of resulting sampling algorithms.
In fact, the contraction estimate in $W_p$ distance combined with a local error bound
of a discretization scheme would lead to a global error bound of the scheme;
see e.g. \cite{pages2023unadjusted,schuh2024conditions}
for detailed discussions about this approach.
Reverse transport inequalities quantify the regularizing effect of the noise
by bounding relative entropy or R\'enyi entropy at positive times in terms of the initial separation, even for distinct deterministic starts,
where the initial divergence is infinite~\cite{lu2025long}.
A pointwise relative entropy bound proportional to $\|x-y\|^2$
also gives a bound in squared $W_2$ distance
for general initial laws \cite[Theorem~4]{altschuler2024shifted}. Such reverse transport inequalities have been used to derive global error bounds
for Langevin-based sampling schemes in relative entropy
\cite{altschuler2025shifted,altschuler2024faster, lytras2026error}
and in R\'enyi entropies \cite{altschuler2026shifted}.

Contractive estimates of the form \eqref{eq:contract} have been well-studied in the literature under the assumption that the potential $U$
is globally strongly convex. In fact, in this case a simple synchronous coupling argument leads
to exponential contraction of Wasserstein distances $W_p$ for any $p\in [1,\infty]$.
Moreover, thanks to the equivalence between the $m$-strong convexity of $U$
and a curvature-dimension inequality $CD(m,\infty)$
of the generator $\mathcal{L}$ associated with \eqref{eq:sde0}
in the sense of Bakry–\'Emery, one has the globally contractive gradient estimate
$\Gamma(P_t f) \leq e^{-2m t} P_t\Gamma(f)$,
where $\Gamma(f) = \frac{1}{2}\mathcal{L}(f^2) - \mathcal{L}(f) f = |\nabla f|^2$
is the carr\'e du champ associated to the generator $\mathcal{L}$ of the process. According to Kuwada's duality \cite{Kuwada},
the contraction of the gradient estimate of the semigroup is equivalent
to the contraction in $W_2$. Furthermore, from the seminal work of von Renesse and Sturm \cite{von2005transport},
the contraction of all $W_p$ distances are equivalent
under the curvature-dimension condition.
Under the strong convexity of $U$, the invariant measure $\mu$ is log-concave
and satisfies a log-Sobolev inequality, which implies exponential decay
of the semigroup to equilibrium in relative entropy.
Moreover, the paper \cite{cao2019exponential} proves exponential decay
to equilibrium in R\'enyi entropy of every order $\alpha>1$
from sufficiently regular initial densities. For two evolving laws of \eqref{eq:sde0} with two different initial conditions,
\cite{bobkov2001hypercontractivity,wang2010harnack} proved
the reverse transport inequality \eqref{eq:contract} for the relative entropy
using hypercontractivity arguments from \cite{wang1997logarithmic}. Altschuler and Chewi~\cite{altschuler2024shifted} established
reverse transport inequalities of the form \eqref{eq:contract}
for $\alpha$-R\'enyi entropies using a shifted composition.
However, their bounds are exponentially contractive in large time
only when $U$ is strongly convex.

For SDEs with a drift that is only dissipative at large separations,
including Langevin SDE \eqref{eq:sde0} with certain non-convex potentials,
Eberle~\cite{eberle2016reflection} used reflection coupling
with a concave cost comparable to Euclidean distance
to obtain exponential contraction in $W_1$ up to a multiplicative constant. For elliptic diffusions whose drift contracts distances
whenever one of the points lies outside a compact set,
Monmarch\'e~\cite[Theorem~1.2]{monmarche2023wasserstein} obtained $W_p$ contraction
for each fixed $p\geq2$ at sufficiently high diffusivity (or temperature).
Monmarch\'e~\cite{monmarche2026long} later gave criteria for $W_p$ contraction
via synchronous coupling, including a Feynman--Kac spectral criterion
that applies to some degenerate diffusions. However, as noted in~\cite{monmarche2026long}, whether $W_p$ contraction holds
for Langevin diffusions at arbitrary positive temperature remained an open question. Under suitable semiconvexity assumption on the potential,
we prove exponential $W_p$ contraction at every fixed positive temperature,
with constants uniform over $1\leq p\leq \infty$.
This rules out the proposed low-temperature obstruction to Wasserstein contraction
for this class of potentials.

Under a possibly negative lower curvature bound, Wang~\cite{wang2010harnack}
established a fixed-time relative entropy bound for two evolved laws
in terms of the squared $W_2$ distance between their initial laws. Altschuler and Chewi~\cite{altschuler2024shifted} obtained analogous
R\'enyi entropy bounds with a quadratic cost for point-mass initializations
and an exponential transport cost for general initial laws.
When the curvature lower bound is negative,
the time-dependent coefficients in these estimates do not decay to zero.
Ren and Wang~\cite{renwang2026bicoupling} obtained finite-time entropy comparisons
that also allow the two diffusions to have different drift and diffusion coefficients. At sufficiently high temperature,
Monmarch\'e~\cite{monmarche2023wasserstein} combined $W_2$ contraction
of the transition laws with a fixed-time log-Harnack inequality
to prove exponential decay of relative entropy to equilibrium.
The same argument gives an exponentially decaying relative entropy bound
between two evolving laws, with the squared $W_2$ distance
between their initial laws as the cost. With a similar high temperature assumption,
the work \cite{MonmarcheRenWang2024} derived a uniform-in-time log-Sobolev inequality
for the solutions of a class of time-inhomogeneous Fokker-Planck equations.
Under dissipativity at large separations, Lu and Wang~\cite{lu2025long} combined
reflection coupling with a shifted Girsanov argument to obtain dimension-free,
exponentially decaying bounds on the relative entropy
and R\'enyi entropy between transition laws. Their bounds depend linearly on $\|x-y\|$ at small separations.
An earlier version of the work \cite{lu2025long} raised the question
of quadratic dependence on the initial separation. Lu, Mattingly, and Wang \cite{LMW26} subsequently obtained such bounds
for each fixed finite R\'enyi order, including relative entropy,
for a class of possibly non-gradient drifts that are dissipative at large distances.
A closer inspection of their proof (see,
e.g., \cite[equation (25)]{LMW26}) suggests that, for a fixed exponential decay rate,
the resulting prefactor grows exponentially in the R\'enyi order.
In contrast, for gradient drifts, we derive an explicit bound
that depends linearly on the R\'enyi order
by exploiting a uniform log-Sobolev inequality for the transition laws.
This linear dependence is crucial for passing
from entropy estimates to an $L^1$ gradient estimate for the semigroup and, via a Gaussian-type isoperimetric inequality, to a $W_\infty$ contraction estimate.

\subsection{Summary of main contributions}
\begin{itemize}

  \item Under Assumption~\ref{ass:U}, we establish dimension-free Poincar\'e,
    log-Sobolev and Gaussian-type isoperimetric inequalities for the transition laws $P_t^x$, uniformly in time $t$
    and in the initial condition $x$ (see Theorems~\ref{thm:uniform-PIq},
    \ref{thm:uniform-LSI} and~\ref{thm:iso}, and Corollary~\ref{cor:uniform-cheeger}).

  \item We prove reverse transport inequalities
    for relative entropy with a quadratic cost in the initial laws
    (see Corollary~\ref{cor:LSI-KL} and Theorem~\ref{thm:PI-KL}).

  \item We establish dimension-free, exponentially decaying
    reverse transport inequalities for R\'enyi divergence of every order $\alpha>1$,
    with a quadratic cost for deterministic initial conditions (see Theorem \ref{thm:renyi-points}) and an exponential transportation cost
    for general initial distributions (see Corollary \ref{thm:renyi-laws}). In the latter case, exponential decay follows
    under a suitable exponential moment condition on the initial coupling.

  \item We prove an exponentially decaying $L^1$ gradient estimate
    of the semigroup $P_t$, from which we derive
    a dimension-free exponential contraction of the Langevin semigroup in $W_p$
    for every $1\leq p\leq\infty$ at arbitrary positive temperature,
    with constants independent of $p$ (see Theorem~\ref{thm:Winfty}).

\end{itemize}

\subsection{Sketch of proof strategy}
The key ingredient in proving exponential $W_p$ contraction
for $1\leq p\leq \infty$ is a uniform log-Sobolev inequality
for the transition laws $P_t^x$ of the Langevin diffusion. It is well-known that Kuwada's duality~\cite[Theorem~2.2]{Kuwada} relates
$W_p$ contraction to a decaying $L^q$ gradient estimate of the semigroup $P_t$
for conjugate exponents $p$ and $q$ with $1\leq p,q\leq \infty$. We will establish the strongest $L^1$ gradient estimate of $P_t$
from the uniform log-Sobolev inequality of $P_t^x$, from which
we can derive exponential $W_p$ contraction estimates for all $1\leq p\leq \infty$. 
For $p=q=2$, we also derive the $L^2$ gradient estimate of $P_t$ directly
from the uniform Poincar\'e inequality of $P_t^x$. We note that such a connection between $W_2$ contraction
and uniform Poincar\'e inequality is not new.
In fact, Bolley and Gentil~\cite[Example~3 and Theorem~2]{bolley2010phi} established the classical equivalence among the Bakry--\'Emery's
curvature-dimension condition $CD(\rho,\infty)$,
the gradient bound $\Gamma(P_t f)\leq e^{-2\rho t}P_t\Gamma(f)$,
and the Poincar\'e inequality for each transition law at positive time $t>0$
with variance coefficient $2\int_0^t e^{-2\rho s}\dd s$. For $\rho>0$, this coefficient is uniformly bounded by $1/\rho$,
and the gradient bound gives a $W_2$ contraction factor of $e^{-\rho t}$. Moreover, in the same work \cite{bolley2010phi}, the authors also established a similar equivalence
between the curvature dimension condition and the uniform $L^q$ Beckner-type
inequalities for the transition laws for $q\in (1,2)$.

Going beyond the positive curvature dimension condition,
we establish uniform Poincar\'e and log-Sobolev inequalities
for the transition laws of the Langevin diffusion
under a dissipativity-at-large-separation assumption on $U$
(see Assumption \ref{ass:U}). The key idea of the proof is to couple the target Langevin diffusion,
whose drift need not be globally dissipative, with a reference Langevin diffusion driven by a strongly convex potential
in such a way that the distance between the two processes remains uniformly bounded in time;
see Lemma \ref{lem:convexification} and Lemma \ref{lem:reference-coupling}. The strong convexity implies that the marginal laws
of the reference process satisfy uniform Poincar\'e and log-Sobolev inequalities;
see Lemma~\ref{lem:reference-coupling}. To transfer the uniform functional inequalities of the marginal laws
associated to the reference diffusion to that of the target diffusion, we write the transition law $P_t^x $ at a positive time $t$
as a mixture $P_t^x = \int P_{\delta}^z P_{t-\delta}^x(\dd z)$
of component laws $P_{\delta}^z$ for some $0<\delta<t$. Then in the same spirit as \cite{CCNW}, the functional inequalities
of the mixture $P_t^x$ can be decomposed into two parts: the functional inequalities within each component $P_{\delta}^z$
and the functional inequalities of the component means $P_\delta f(z)$
with respect to the mixing law $P_{t-\delta}^x$.
For the Poincar\'e inequality, we aim to control the fluctuation
of an admissible $f$ under the mixture $P_t^x$ in terms of $P_t|\nabla f|^2(x)$.
We decompose the fluctuation of the mixture into the mean of the fluctuations
within each component and the fluctuation of the component means. It is easy to control the fluctuations within
each component using a finite-time Poincar\'e inequality for $P_\delta^z$
(see \eqref{eq:finite-PI}). However, controlling the fluctuation of the component means
under the law $P_{t-\delta}^x$ is more intricate
due to the non-globally dissipative nature of the drift. To deal with this, we first bound the fluctuation of the component means
under the transition laws $Q_{t-\delta}^x$ of a globally dissipative reference diffusion,
by taking advantage of the uniform Poincar\'e inequality of $Q_{t-\delta}^x$.
Then we estimate the fluctuation difference of the component means under two different laws in terms of $P_t|\nabla f|^2(x)$
by leveraging the aforementioned bounded coupling
between the laws $P_{t-\delta}^x$ and $Q_{t-\delta}^x$ and a Harnack-type bound
on the density ratio of the transition kernels started at the coupled points.
We refer to the key Lemma \ref{lem:PI-transferq}
for a detailed proof of the transfer estimate.

For the uniform log-Sobolev inequality,
we follow the same mixture decomposition strategy as in \cite{CCNW}. With $s=\delta+h$ as in \eqref{eq:constants-s} and $t>s$ we decompose the entropy of an admissible $f^2$
under the mixture $P_t^x = \int P_{s}^z P_{t-s}^x(\dd z)$ into the mean
entropy within its components $ P_{s}^z$ and the entropy of the component means
with respect to the mixing law $P_{t-s}^x$. The first term can be controlled by a finite-time log-Sobolev inequality
(see Lemma \ref{lem:finite-LSI}). For the second term, the log-Sobolev inequality
for the reference laws $Q_{t-s}^x$ and the bounded coupling between $P_{t-s}^x$
and $Q_{t-s}^x$ yield a defective transport-entropy inequality with an additive error for the mixing law (see Lemma~\ref{lem:defective-T2}).
This defective transport-entropy inequality together
with a log $\chi^2$-divergence bound on the density ratio of the transition kernels
started at coupled points allows us to control the entropy of the component means
under $P_{t-s}^x$ in terms of $P_t|\nabla f|^2(x)$ up to an additive error.
This ultimately leads to a defective log-Sobolev inequality on $P_t^x$
which can be tightened to a log-Sobolev inequality
using the established Poincar\'e inequality on $P_t^x$. We refer to Lemma \ref{lem:LSI-transfer} for a complete proof.

To obtain the reverse transport inequality for the R\'enyi entropy
of order $\alpha>1$, we adapt the proof of \cite[Lemma~3.4]{cao2019exponential}
to derive a hypercontractivity estimate for the transition laws
from the uniform log-Sobolev inequality (see Lemma~\ref{lem:hypercontractivity}).
Combining this estimate with a finite-time integrability bound
on the density ratio of two transition laws started at distinct points
yields an upper bound on their R\'enyi entropy that decays exponentially in time
(see Theorem~\ref{thm:renyi-points} and Corollary~\ref{thm:renyi-laws}).
Letting $\alpha\downarrow1$ gives the relative entropy estimate for point masses, which extends to general initial laws by joint convexity.

The hypercontractivity estimate of the transition law $P_t^x$ also gives a Gaussian-type isoperimetric inequality,
which bounds the perimeter of a set $E$ of probability $a=P_t^x(E)\leq1/2$
from below by a positive multiple of $J(a)$,
where $J$ is an isoperimetric profile defined by \eqref{eq:J}. Such an isoperimetric inequality together with the reverse transport inequality
for the R\'enyi entropy yields an $L^1$ gradient estimate for the semigroup $P_t$,
which ultimately leads to exponential $W_p$ contraction estimates of $P_t$
for all $1\leq p\leq \infty$.
Moreover, under the sole assumption of semiconvexity of $U$,
we establish the equivalence between the uniform log-Sobolev inequality for the transition laws and exponential $W_\infty$ contraction of the semigroup
(see Proposition~\ref{prop:converse-LSI}).
This equivalence may be of independent interest.

\subsection{Author's note}
All results in this paper, except those in the Appendices A and B
concerning the optimization of constants in Poincar\'e,
log-Sobolev and isoperimetric inequalities,
were obtained before November 2026 without AI use. As the author plans to expand and improve the results in the coming months,
he became aware of the recently revised preprint
by Lu, Mattingly, and Wang~\cite{LMW26}, in which they strengthened the earlier reverse transport inequality for R\'enyi divergence in \cite{lu2025long}
by establishing sharp quadratic dependence on the distance between the initial points. This development, together with the rapid growth in the use
of AI-assisted mathematical proofs in the last few months, led the author
to make the manuscript publicly available earlier than originally planned.

\subsection{Statement on AI use.}
In preparing this manuscript, the author used OpenAI’s ChatGPT
and Codex to identify relevant literature, check mathematical arguments,
and improve the exposition.
In particular, GPT-6.3 Astra assisted in refining earlier versions of Lemmas A.1, A.2, and B.1,
which concern the optimization of dimension-free constants
in the Poincar\'e, log-Sobolev, and isoperimetric inequalities. Although GPT assisted in identifying optimal parameter choices,
the author extensively rewrote the proofs to improve their clarity and readability. The author takes full responsibility for the mathematical ideas,
proofs, and all revisions made with the assistance of these tools.

\subsection{Organization of the paper}
The remainder of the paper is organized as follows.
In Section~\ref{sec:main}, we introduce the diffusion process,
recall the relevant functional inequalities, and state our main results.
After presenting some preliminary results in Section~\ref{sec:preliminaries},
we establish the uniform Poincar\'e and log-Sobolev inequalities
for the transition laws of Langevin diffusion in Section~\ref{sec:proof-PI}. In Section~\ref{sec:proof-entropy}, we derive a hypercontractivity estimate
for the Langevin semigroup and use it to establish reverse transport inequalities
for R\'enyi entropy and relative entropy. Section~\ref{sec:endpoint} is devoted to the proof
of a uniform Gaussian-type isoperimetric inequality for the transition laws
and the resulting $W_p$ contraction estimates for all $1\leq p\leq\infty$. In Section~\ref{sec:Wr}, we provide refined decay rates
for $W_2$ and relative entropy. Finally, Appendices~\ref{sec:pconsts} and~\ref{sec:iso-opt} contain technical lemmas
concerning the optimization of the Poincar\'e and log-Sobolev constants
and the isoperimetric bound, respectively.
\section{Setting and main results}\label{sec:main}

\subsection{Setting and assumptions}
Let $d\geq 1$ and $U\in C^2(\R^d)$. Consider
\begin{equation}\label{eq:sde}
  \dd X_t^x=-\nabla U(X_t^x)\dd t+\sqrt 2\dd B_t,
  \qquad X_0^x=x,
\end{equation}
with generator and semigroup
\[
  \cL=\Delta-\nabla U\cdot\nabla,
  \qquad P_tf(x)=\E[f(X_t^x)].
\]
For $x\in \R^d$ and $t>0$, define the probability measure $P_t^x=P_t(x,\cdot)$
with density function $z \mapsto p_t(x,z)$.
For an initial probability measure $\nu$, we use $\nu P_t$ to denote its law
after evolution for time $t$, i.e. $\nu P_t (dy) = \int \nu(dx) P_t(x,dy)$. For a bounded measurable function $f$, we denote by $P_tf(x) = \E_{P_t^x} [f]$.

We make the following assumption on the potential function $U$.

\begin{assumption}\label{ass:U}
There exist $K\geq0$, $m>0$, and $R\geq0$ such that
\begin{align}
  \nabla^2U(z)&\succeq-K\Id
       &&\text{for every }z\in\R^d, \label{eq:semiconvex}\\
  \ip{\nabla U(z)-\nabla U(w)}{z-w}
       &\geq m|z-w|^2
       &&\text{whenever }|z-w|\geq R. \label{eq:infinity}
\end{align}
\end{assumption}
Define for $r>0$,
\[
  \kappa_U(r)
  =\inf_{\substack{z,w\in\R^d\\|z-w|=r}}
       \frac{\ip{\nabla U(z)-\nabla U(w)}{z-w}}{r^2}.
\]
Then $\liminf_{r\to\infty}\kappa_U(r)>0$ thanks to \eqref{eq:infinity}. Note that condition \eqref{eq:semiconvex} is equivalent to
\begin{equation}\label{eq:one-sided}
 \ip{\nabla U(z)-\nabla U(w)}{z-w}\geq-K|z-w|^2, 
 \quad z,w\in\R^d.
\end{equation}
Under \eqref{eq:semiconvex} alone, the SDE has a unique global pathwise solution.
In fact, since $-\nabla U$ is locally Lipschitz,
the SDE \eqref{eq:sde} has a pathwise unique solution up to an explosion time. Furthermore,
\[
 \cL|z|^2
 =2d-2\ip{\nabla U(z)}z
 \leq 2d+(2K+1)|z|^2+|\nabla U(0)|^2.
\]
Hence applying the quadratic Lyapunov function for a stopped process
and Gr\"onwall's inequality, it is easy to see that the SDE cannot explode
at finite time and has finite second moments on every finite time interval.
Namely, $\nu P_t\in\cP_2(\R^d)$ for $t>0$ if $\nu\in\cP_2(\R^d)$.\\

\paragraph{\textbf{Functional inequalities and notations.}} 
For a probability measure $\nu$ on $\R^d$ and a test function $f\in L^2(\nu)$ , we set
\[
  \Var_\nu(f)=\int f^2\dd\nu-\left(\int f\dd\nu\right)^2.
\]
We say that $\nu$ satisfies a Poincar\'e inequality
if there exists a constant $C>0$ such that for every $f\in C_c^\infty(\R^d)$,
\[
  \Var_\nu(f)\leq C\int|\nabla f|^2\dd\nu.
\]
The smallest constant $C$ satisfying the inequality above is called
the Poincar\'e constant, denoted by $\CP(\nu)$. For $q\geq1$, let $C_q(\nu)$ be the optimal constant in the $L^q$ Poincar\'e inequality
\[
 \left(\int |f-\nu f|^q\dd\nu\right)^{1/q}
 \leq C_q(\nu)\left(\int|\nabla f|^q\dd\nu\right)^{1/q} \quad \text{ for all } f\in C_c^\infty(\R^d).
\]
In particular, $C_2(\nu)^2=\CP(\nu)$.

For a nonnegative function $g$, that is integrable with respect to $\nu$, we define
\[
 \Ent_\nu(g)=\int g\log g\dd\nu
       -\left(\int g\dd\nu\right)\log\left(\int g\dd\nu\right),
\]
where we use the convention $0\log0=0$. The measure $\nu$ satisfies a logarithmic Sobolev inequality with the constant $\CLS(\nu)$ if for every $f\in C_c^\infty(\R^d)$,
\begin{equation}\label{eq:lsi}
   \Ent_\nu(f^2)\leq 2\CLS(\nu)\int|\nabla f|^2\dd\nu.
\end{equation}
For an arbitrary probability measure $\nu$, the above functional inequalities extend
by a standard approximation argument to all bounded $C^1$ functions
with bounded gradient, with the same optimal constants. If $\nu$ admits a continuous and strictly positive Lebesgue density, we define,
for $1\leq q<\infty$, the weighted Sobolev space
\[
W^{1,q}(\nu)
:=
\left\{
f\in W_{\rm loc}^{1,q}(\R^d):
\int (|f|^q+|\nabla f|^q)\,\dd\nu<\infty
\right\},
\]
and set $H^1(\nu)=W^{1,2}(\nu)$.
In this case, a standard density argument shows that the $L^q$ Poincar\'e inequality
and the logarithmic Sobolev inequality extend to $W^{1,q}(\nu)$ and $H^1(\nu)$,
respectively, with the same optimal constants. These regularity conditions are satisfied by the transition laws
of the Langevin diffusion \eqref{eq:sde} at every positive time.

For probability measures $\nu \ll \rho$, their relative entropy
or Kullback-Leibler divergence is
\[
 H(\nu\mid\rho)=
  \Ent_{\rho}(f) ,
       \textrm{ where } f=\dd\nu/\dd\rho.
\]
We set $H(\nu\mid\rho)=+\infty$ if $\nu$ is not absolutely continuous with respect to $\rho$.
The following Donsker–Varadhan variational formula will be useful in some of the proofs:
\begin{equation}\label{eq:KL-variational}
 H(\nu\mid\rho)
 =\sup_{g\in B_b(\R^d)}
       \left\{\int g\dd\nu-\log\int e^g\dd\rho\right\},
\end{equation}
where $B_b(\R^d)$ denotes the bounded Borel functions.
Define also the chi-square divergence
\[
 \chi^2(\nu\mid\rho)
 =\int\left(\frac{\dd\nu}{\dd\rho}-1\right)^2\dd\rho 
\]
when $\nu\ll\rho$, and set it equal to $+\infty$ otherwise. In particular,
\begin{equation}\label{eq:chi1}
  1+\chi^2(\nu\mid\rho)=\int(\dd\nu/\dd\rho)^2\dd\rho.
\end{equation}
For $\alpha>1$, the $\alpha$-R\'enyi entropy between $\nu$ and $\rho$ is
\[
 D_\alpha(\nu\mid\rho)
 =\frac{1}{\alpha-1}\log\int
           \left(\frac{\dd\nu}{\dd\rho}\right)^\alpha\dd\rho, \text{ if } \nu \ll \rho, 
\]
with $D_\alpha(\nu\mid\rho)=+\infty$ otherwise.
We set $D_1(\nu\mid\rho)=H(\nu\mid\rho)$.

For $1\leq p<\infty$, let $\cP_p(\R^d)$ denote the probability measures
with finite $p$-th moment and define the $p$-Wasserstein distance
between $\nu,\eta\in\cP_p(\R^d)$ by
\[
 W_p(\nu,\eta)
 =\inf_{\pi\in\Pi(\nu,\eta)}
       \left(\iint |z-w|^p\pi(\dd z,\dd w)\right)^{1/p},
\]
where $\Pi(\nu,\eta)$ is the set of all couplings of $\nu$ and $\eta$. For $p=\infty$, we use the extended distance
\[
 W_\infty(\nu,\eta)=\inf_{\pi\in\Pi(\nu,\eta)}
       \operatorname*{ess\,sup}_{(z,w)\sim\pi}|z-w|.
\]
We also use the coupling formula for $W_p$ when the individual $p$-th moments
are infinite, allowing the value $+\infty$.

\subsection{Uniform Poincar\'e and log-Sobolev inequalities}

For $r>0$, define functions
\begin{equation}\label{eq:Phi-b}
 \Phi_K(r)=
 \begin{cases}
   (e^{2Kr}-1)/K,&K>0,\\
   2r,&K=0,
 \end{cases}
 \text{ and }
 b_K(r)=
 \begin{cases}
   K/(1-e^{-2Kr}),&K>0,\\
   1/(2r),&K=0.
 \end{cases}
\end{equation}
Define constants
\begin{equation}\label{eq:reference-constants}
 B_0=\frac{(K+m)R^2}{2},\qquad
 D_0^2=\frac{2B_0}{m}=\frac{(K+m)R^2}{m}.
\end{equation}
For $\delta>0$, define
\begin{equation}\label{eq:Edelta}
 E_2(\delta)=\exp\left(\frac{b_K(\delta)D_0^2}{2}\right)
\end{equation}
and
\begin{equation}\label{eq:Lq-PI-constantq}
 A_2(\delta):=E_2(\delta)
 \left(\sqrt{\Phi_K(\delta)}+e^{K\delta}m^{-1/2}\right).
\end{equation}

The first main results of this paper
are the following uniform Poincar\'e and log-Sobolev inequalities
for the marginal laws of the Langevin diffusion under Assumption~\ref{ass:U}.

\begin{theorem}[Dimension-free uniform Poincar\'e inequality]\label{thm:uniform-PIq}
Suppose Assumption~\ref{ass:U} holds. Then, for any $\delta>0$, all $x\in\R^d$, $t>0$, and bounded Lipschitz $f$,
\begin{equation}\label{eq:uniform-Lq-PI}
 \Var_{P_t^x}(f)\leq A_2^2\,P_t|\nabla f|^2(x),
\end{equation}
where $A_2=A_2(\delta)$. In particular,
\[
 \sup_{x\in\R^d}\sup_{t>0}\CP(P_t^x)\leq A_2^2<\infty.
\]
\end{theorem}

To state the uniform log-Sobolev bound, we set
\begin{align}
  h&= h(\delta) = \frac1{2m}\log_+\left(\frac{8b_K(\delta)}m\right),
  &s&=s(\delta)=\delta+h, \label{eq:constants-s}\\
  c_0&=b_K(\delta)R^2,
  &\beta&=b_K(\delta)e^{-2mh}.
       \label{eq:constants-LSI-comparison}
\end{align}
where $\log_+ x=\max\{0,\log x\}$ for $x>0$. Note that with the choice of $h$ in \eqref{eq:constants-s}, we have
\[\beta  \leq\frac m8.\]

\begin{theorem}[Dimension-free uniform log-Sobolev inequality]\label{thm:uniform-LSI}
Suppose Assumption~\ref{ass:U} holds, and set
\begin{equation}\label{eq:constants-LSI}
 L_* = L_\ast(\delta):=3\Phi_K(s)+(1+c_0+8\beta D_0^2)A_2^2(\delta),
\end{equation}
where $s,c_0,\beta$ are defined
in \eqref{eq:constants-s}--\eqref{eq:constants-LSI-comparison}. Then, for every $x\in\R^d$, $t>0$, and bounded Lipschitz function $f$,
\begin{equation}\label{eq:uniform-LSI}
 \Ent_{P_t^x}(f^2)
 \leq 2L_*\,P_t|\nabla f|^2(x).
\end{equation}
In particular,
\[
 \sup_{x\in\R^d}\sup_{t>0}\CLS(P_t^x)\leq L_*<\infty.
\]
The constant $L_*$ depends only on $K,m,R,\delta$, and is independent of $d$.
\end{theorem}

\begin{remark}[Optimizing Poincar\'e bound]\label{rmk:const}
One can optimize the choice of $\delta$ in \eqref{eq:Lq-PI-constantq}
to minimize the bound $A_2$ on the square root of the Poincar\'e constant. Specifically, thanks to Lemma \ref{lem:Aq} from Appendix \ref{sec:pconsts},
the following upper bound for the minimal $A_2$ holds:
\begin{equation}\label{eq:Aqd}
  \inf_{\delta > 0}A_2(\delta) \leq \begin{cases}
   \left(\frac1{\sqrt K}+\frac1{\sqrt m}\right) \left(R\sqrt{K(1+K/m)}+1\right) \exp\Big(\frac{K(1+K/m)R^2}{2}+\frac12\Big) & \text{ if } K>0,\\
   \sqrt e
             \left( R+\frac1{\sqrt m}\right) & \text{ if } K=0.
\end{cases}
\end{equation}
While our upper bound for $A_2$ is dimension-free,
it is likely suboptimal in its dependence on the other parameters. It is nevertheless instructive to compare our estimate
with the Poincar\'e bound for the invariant measure obtained from Eberle's reflection coupling approach \cite{eberle2016reflection}.
In fact, Eberle \cite{eberle2016reflection} obtained a quantitative contraction rate in $W_1$:
\[
W_1(\nu P_t, \eta P_t) \leq M e^{-c t} W_1(\nu, \eta), \quad t\geq 0,
\]
for some $M,c>0$.
Since $P_t$ is reversible with respect to $\mu$, we may apply \cite[Proposition~30]{ollivier2009ricci} to $P_t$
for all sufficiently large $t$. Letting $t\to\infty$ and using $M^{1/t}\to1$, we obtain the Poincar\'e bound $C_P(\mu)\leq 1/c$.
According to \cite[Lemma 1]{eberle2016reflection},
when $K R^2 \geq 8$ and $m \gg K$, the following upper bound holds:
\[
C_P(\mu) 
\leq 1/c 
\lesssim K^{-\frac{3}{2}} R^{-1} \exp\left(\frac{K R^2}{8}\right). 
\]
The double-well example in \cite[Example 4]{eberle2016reflection} illustrates
that exponential dependence on the barrier parameter is unavoidable in general. In view of \eqref{eq:Aqd}, our uniform Poincaré bound exhibits the same order
of dependence on $KR^2$ in the exponent when $m\gg K$,
although the numerical constant in the exponent is larger. Moreover, our estimate holds uniformly over all transition laws,
including those at arbitrarily small positive times.

\end{remark}

\begin{remark}[Optimizing log-Sobolev bound]\label{rem:LSI-optimization}
According to Lemma \ref{lem:Lstar}, the log-Sobolev constant $L_\ast(\delta)$
in \eqref{eq:constants-LSI} can also be optimized over $\delta>0$. In particular, the bound \eqref{eq:Lstaropt} implies for $K>0$ and $R>0$,
\[
\inf_{\delta>0} L_\ast(\delta) \leq C(K,m,R) \exp\left(K\left(1+\frac{K}{m}\right)R^2 + \frac{K}{m} \log_+\left(\frac{8K}{m} + \frac{8}{(K+m)R^2}\right)\right),
\]
where $C(K,m,R)$ depends at most polynomially in $K,m,R,K^{-1},m^{-1}$.
Compared to the optimized Poincar\'e bound in \eqref{eq:Aqd}, this estimate
for the log-Sobolev constant contains an additional exponential factor arising
from the extra smoothing time needed to obtain long-time control
of $\chi^2$-divergence between the transition laws (see Lemma \ref{lem:long-chi}). This control is required to apply a transfer argument
for proving the uniform log-Sobolev inequality in Theorem \ref{thm:uniform-LSI}.

For $K=0$ and $R>0$, we have
\begin{equation}\label{eq:LSI-explicit-choice-K0}
 \inf_{\delta>0}L_*(\delta)
 \leq 3\left(R^2+\frac8m\right)
     + 10e
        \left(\sqrt{R^2+\frac8m}+\frac1{\sqrt m}\right)^2.
\end{equation}
In particular, this is bounded by a universal constant times $R^2+m^{-1}$.
\end{remark}

\begin{remark}[Arbitrary positive temperature]\label{rem:temperature}
Consider the Langevin diffusion with the temperature $\tau>0$:
\begin{equation}\label{eq:scaledSDE}
 \dd X_t=-\nabla U(X_t)\dd t+\sqrt{2\tau}\dd B_t.
 \qquad X_0=x,\qquad \tau>0,
\end{equation}
Denote its transition law by $P_{t,\tau}^x$ and its semigroup by $P_{t,\tau}$.
The process $Y_r=X_{r/\tau}$ has unit temperature and potential $U/\tau$,
which satisfies Assumption~\ref{ass:U} with $K'=K/\tau$, $m'=m/\tau$, and $R'=R$. Taking $\delta'=\tau\delta$, we have
\[
 (D_0')^2=D_0^2,\qquad
 \Phi_{K'}(\tau r)=\tau\Phi_K(r),\qquad
 b_{K'}(\tau r)=b_K(r)/\tau.
\]
Consequently, Theorem~\ref{thm:uniform-PIq} applies at every positive temperature.
More precisely, for $\delta>0$, define
\begin{equation}\label{eq:temperature-Lq-constant}
 A_{2,\tau}(\delta)
   =\sqrt\tau\exp\left(\frac{b_K(\delta)D_0^2}{2\tau}\right)
       \left(\sqrt{\Phi_K(\delta)}
                    +\frac{e^{K\delta}}{\sqrt m}\right).
\end{equation}
Then, for every bounded Lipschitz $f$, $x\in\R^d$, and $t>0$,
\begin{equation}\label{eq:temperature-Lq-PI}
 \Var_{P_{t,\tau}^x}(f)
 \leq A_{2,\tau}(\delta)^2 P_{t,\tau}|\nabla f|^2(x).
\end{equation}
In particular, $\sup_{x\in\R^d,\,t>0}\CP(P_{t,\tau}^x) \leq A_{2,\tau}(\delta)^2$.
The optimization in Remark~\ref{rmk:const} rescales in the same way. For $K>0$, with $\alpha_\tau=KD_0^2/\tau$, it yields
\[
 \inf_{\delta>0}A_{2,\tau}(\delta)
 \leq\sqrt\tau
       \left(\frac1{\sqrt K}+\frac1{\sqrt m}\right)
       (1+\sqrt{\alpha_\tau})e^{(\alpha_\tau+1)/2}.
\]
For $K=0$ and $R>0$, the choice $\delta=R^2/(2\tau)$ gives
\[
 A_{2,\tau}(\delta)
 \leq\sqrt e
       \left(R+\sqrt{\frac\tau m}\right).
\]

Theorem~\ref{thm:uniform-LSI} and Lemma~\ref{lem:Lstar} rescale in the same way.
For a physical time $\delta>0$, set
\[
 h=h(\delta)=\frac1{2m}\log_+\left(\frac{8b_K(\delta)}m\right),
 \qquad s=\delta+h.
\]
The corresponding times for the potential $U/\tau$ are $h'=\tau h$ and $s'=\tau s$, while the comparison constants are $c_0'=b_K(\delta)R^2/\tau$
and $\beta'=\min\{b_K(\delta),m/8\}/\tau$. Consequently, for every $x\in\R^d$ and $t>0$,
the law $P_{t,\tau}^x$ satisfies a log-Sobolev inequality with constant
\begin{equation}\label{eq:temperature-LSI-constant}
\begin{aligned}
 L_{*,\tau}(\delta)
 &=3\tau\Phi_K(\delta+h)\\
 &\quad+\left(1+\frac{b_K(\delta)R^2}{\tau}
       +\frac{\min\{8b_K(\delta),m\}D_0^2}{\tau}\right)
       A_{2,\tau}(\delta)^2.
\end{aligned}
\end{equation}
For $K>0$ and $R>0$, set
\[
 \alpha_\tau=\frac{K(1+K/m)R^2}{\tau},\qquad
 M_\tau=\max\left\{1,\frac{8K}{m}
                    +\frac{8\tau}{(K+m)R^2}\right\}.
\]
The choice $\delta_{*,\tau}=K^{-1}\arcsinh(\sqrt{\alpha_\tau}/2)$
and \eqref{eq:Lstaropt}, applied with $K'=K/\tau$ and $m'=m/\tau$, give
\begin{equation}\label{eq:temperature-LSI-optimized}
\begin{aligned}
 \inf_{\delta>0}L_{*,\tau}(\delta)
 &\leq L_{*,\tau}(\delta_{*,\tau})\\
 &\leq\frac{3\tau}{K}\bigl[(2+\alpha_\tau)M_\tau^{K/m}-1\bigr]\\
 &\quad+\tau
       \left(2+\frac{(2K+m)R^2}{\tau}\right)
       \left(\frac1{\sqrt K}+\frac1{\sqrt m}\right)^2\\
 &\qquad\times(1+\sqrt{\alpha_\tau})^2e^{\alpha_\tau+1}.
\end{aligned}
\end{equation}
The factor $M_\tau^{K/m}$ arises from the additional smoothing time needed to establish the uniform log-Sobolev inequality.
Since as $\tau\downarrow0$,
\[
M_\tau^{K/m}\longrightarrow
\max\left\{1,\frac{8K}{m}\right\}^{K/m},
\]
this factor remains bounded in the limit $\tau\downarrow0$. Therefore it does not affect the leading exponential dependence
on the inverse temperature.

For $K=0$ and $R>0$, use instead $\widehat\delta_\tau=\max\{R^2/(2\tau),4/m\}$,
which ensures $h(\widehat\delta_\tau)=0$.
The alternative bound in Lemma~\ref{lem:Lstar} then yields
\begin{equation}\label{eq:temperature-LSI-optimized-K0}
\begin{aligned}
 \inf_{\delta>0}L_{*,\tau}(\delta)
 &\leq L_{*,\tau}(\widehat\delta_\tau)\\
 &\leq 3\left(R^2+\frac{8\tau}{m}\right)
     +10e
       \left(\sqrt{R^2+\frac{8\tau}{m}}
                       +\sqrt{\frac\tau m}\right)^2.
\end{aligned}
\end{equation}
This is bounded by a universal constant times $R^2+\tau/m$.

\end{remark}

\subsection{Reverse transport inequalities for relative entropy and R\'enyi entropy}\label{subsec:renyi}

We first give the bounds that follow from the uniform log-Sobolev inequality.
Section~\ref{subsec:refined} gives a refined estimate for relative entropy
using the uniform Poincar\'e inequality.

For $A>0$ and $K\geq 0$, define
\begin{equation}\label{eq:D}
  C(K,A)=
  \begin{cases}
    \sqrt{(1+KA)^{1+1/(KA)}},&K>0,\\
    \sqrt{e},&K=0.
  \end{cases}
\end{equation}

Using the uniform log-Sobolev inequality from Theorem~\ref{thm:uniform-LSI},
the next theorem establishes the exponential decay of the R\'enyi entropy
between transition laws of \eqref{eq:sde} starting
from two different deterministic points.
\begin{theorem}\label{thm:renyi-points}
Assume \eqref{eq:semiconvex}, and let $L_*$ be a uniform log-Sobolev constant
for the transition laws as in \eqref{eq:uniform-LSI}. For $\alpha>1$ and $t>0$, let
\begin{equation}\label{eq:renyi-coefficient}
 c_\alpha(t)=\frac{\alpha}{2}\inf_{0<u\leq t}
                   b_K(u)e^{-2(t-u)/L_*},
\end{equation}
where $b_K$ is defined in \eqref{eq:Phi-b}. Then for all $x,y\in\R^d$,
\begin{equation}\label{eq:renyi-points}
 D_\alpha(P_t^x\mid P_t^y)\leq c_\alpha(t)|x-y|^2.
\end{equation}
In addition, the infimum in \eqref{eq:renyi-coefficient}
is attained at $u=\min\{t,u_*\}$ with
\[
  u_*  = \begin{cases}
    \log(1+KL_*)/(2K) & \text{ if } K>0, \\
    L_*/2 & \text{ if } K=0.
  \end{cases}
\]
Consequently, with the constant $C(K,L)$ defined in \eqref{eq:D} we have
\begin{equation}\label{eq:calpha}
  c_\alpha(t)=
 \begin{cases}
 \alpha b_K(t)/2, & 0<t\leq u_*,\\
 \alpha C(K,L_*)^2 e^{-2t/L_*}/(2L_*), & t\geq u_*.
 \end{cases}
\end{equation}
\end{theorem}

For relative entropy (or $\alpha=1$), the pointwise estimate in Theorem \ref{thm:renyi-points} extends to general initial laws
with a quadratic transportation cost.

\begin{corollary}\label{cor:LSI-KL}
Under the assumptions of Theorem~\ref{thm:renyi-points},
let $c_1(t)$ be given by \eqref{eq:renyi-coefficient} with $\alpha=1$. For every $t>0$ and $\nu,\eta\in\cP_2(\R^d)$,
\begin{equation}\label{eq:LSI-KL}
 H(\nu P_t\mid\eta P_t)\leq c_1(t)W_2(\nu,\eta)^2.
\end{equation}
In particular, for $x,y\in\R^d$ and bounded Borel $f$ with $\inf f>0$,
\[
 P_t\log f(x)\leq \log P_tf(y)+c_1(t)|x-y|^2.
\]
\end{corollary}

For $\alpha>1$, the corresponding estimate for general initial laws involves an exponential transportation cost.

\begin{corollary}\label{thm:renyi-laws}
Under the assumptions of Theorem~\ref{thm:renyi-points},
let $\alpha>1$ and let $\nu,\eta$ be probability measures on $\R^d$. Then
\begin{equation}\label{eq:renyi-laws}
 D_\alpha(\nu P_t\mid\eta P_t)
 \leq \frac{1}{\alpha-1}\log
      \inf_{\gamma\in\Pi(\nu,\eta)}
      \int e^{(\alpha-1)c_\alpha(t)|x-y|^2}\,\gamma(\dd x,\dd y),
 \qquad t>0.
\end{equation}
In particular,
\begin{equation}\label{eq:decayDa}
  D_\alpha(\nu P_t\mid\eta P_t)
\leq c_\alpha(t)W_\infty(\nu,\eta)^2.
\end{equation}
More generally, suppose that a coupling $\gamma\in\Pi(\nu,\eta)$ satisfies
$M_\kappa=\int e^{\kappa|x-y|^2}\gamma(\dd x, \dd y)<\infty$ for some $\kappa>0$.
Whenever $(\alpha-1)c_\alpha(t)\leq\kappa$, we have
\[
 D_\alpha(\nu P_t\mid\eta P_t)
 \leq \frac{c_\alpha(t)}{\kappa}\log M_\kappa.
\]
In particular, $D_\alpha(\nu P_t\mid\eta P_t)=O(e^{-2t/L_*})$ as $t\to\infty$.
\end{corollary}

\begin{remark}
For every finite $p\geq1$, the estimate \eqref{eq:decayDa} cannot be extended
to a uniform bound in terms of any finite power of $W_p$. Indeed, consider the one-dimensional Ornstein--Uhlenbeck semigroup
with potential $U(z)=z^2/2$.
Then for fixed $\alpha>1$, $t>0$ and $1\leq p,q<\infty$,
\begin{equation}\label{eq:ratioDa}
   \sup_{\substack{\nu,\eta\in\cP_2(\R)\\\nu\ne\eta}}
 \frac{D_\alpha(\nu P_t\mid\eta P_t)}{W_p(\nu,\eta)^q}=+\infty.
\end{equation}
Here the supremum is taken over pairs with $0<W_p(\nu,\eta)<\infty$.
It is infinite even when restricted to measures with finite support.
To see this, set $a=p(1+1/q)$ and take $\eta=\delta_0$
and $\nu_n=(1-n^{-a})\delta_0+n^{-a}\delta_n$ for $n\geq2$. Since the second marginal is a point mass,
\[
 W_p(\nu_n,\eta)^p=\int |x|^p\dd\nu_n(x)=n^{p-a}=n^{-p/q},
 \qquad W_p(\nu_n,\eta)^q=\frac1n.
\]
At time $t>0$, the transition laws from $x=0$ and $x=n$ are $\mathcal N(0,\sigma_t^2)$
and $\mathcal N(m_n,\sigma_t^2)$ with $\sigma_t^2=1-e^{-2t}$ and $m_n=e^{-t}n$. Their likelihood ratio is
\[
 \ell_n(z)=\frac{\dd P_t^n}{\dd P_t^0}(z)
 =\exp\left(\frac{m_n z}{\sigma_t^2}-\frac{m_n^2}{2\sigma_t^2}\right).
\]
The Gaussian moment generating function $\E[e^{sZ}]=e^{s^2\sigma_t^2/2}$
for $Z\sim\mathcal N(0,\sigma_t^2)$
gives $\int\ell_n^\alpha\dd P_t^0 =\exp(\alpha(\alpha-1)m_n^2/(2\sigma_t^2))$. The density of $\nu_n P_t$ relative to $P_t^0$
is $1-n^{-a}+n^{-a}\ell_n\geq n^{-a}\ell_n$. Hence
\[
 D_\alpha(\nu_nP_t\mid\eta P_t)
 \geq \frac{\alpha e^{-2t}n^2}{2(1-e^{-2t})}
      -\frac{a\alpha}{\alpha-1}\log n .
\]
For each fixed $t>0$, $\alpha>1$, and $1\leq p,q<\infty$,
the lower bound diverges as $n\to\infty$, while $W_p(\nu_n,\eta)^q=1/n\to0$.
Their ratio therefore tends to $+\infty$, proving \eqref{eq:ratioDa}.
\end{remark}

\subsection{Uniform Gaussian-type isoperimetric inequality}\label{subsec:iso}

For a probability measure $\mu$ on $\R^d$ and a Borel set $E$,
following \cite[Section 8.5.1]{BGLbook}
(see also Bobkov and Houdr\'e \cite{bobkov1997isoperimetric}),
we define the surface area or perimeter of $E$ with respect to $\mu$ by
\begin{equation}\label{eq:perimeter}
 \operatorname{Per}_\mu(E):=\mu^+(E)
 =\liminf_{h\downarrow0}\frac{\mu(E^h)-\mu(E)}{h},
\end{equation}
where $E^h=\{z\in\R^d:\operatorname{dist}(z,E)<h\}$
is the open $h$-neighborhood of $E$. For $\mu=P_t^x$ and a domain $E$ with smooth compact boundary,
this is the weighted surface area $\int_{\partial E}p_t(x,z)\dd\mathcal H^{d-1}(z)$,
where $\mathcal H^{d-1}$ denotes the $(d-1)$-dimensional Hausdorff measure.

We also define the set function
\[
 a_\mu(E)=\min\{\mu(E),1-\mu(E)\}
\]
and the isoperimetric profile
\begin{equation}\label{eq:J}
 \qquad
 J(a)=a\sqrt{\log(1/a)}, \quad 0< a\leq 1/2,
\end{equation}
where we set $J(0) = 0$. The function $J$ is comparable
to the Gaussian isoperimetric profile $ I(a)=\varphi(\Phi^{-1}(a))$
that appeared in Ledoux's semigroup proofs of isoperimetric inequalities
(see \cite[Section~4]{ledoux1994semigroup} and \cite[Theorem~2]{ledoux1994buser}). Here $\varphi$ and $\Phi$ denote the density and distribution function
of the standard Gaussian measure on $\R$, respectively. Indeed, by \cite[Section 8.5.2]{BGLbook},
\[
I(a)\sim a\sqrt{2\log(1/a)}
 =\sqrt{2}J(a)\qquad\text{as }a\downarrow0.
\]
Consequently, $ I(a)\asymp J(a)$ for all $0\leq a\leq1/2$.

\begin{theorem}[Uniform Gaussian-type isoperimetry]\label{thm:iso}
Assume \eqref{eq:semiconvex} and suppose that the uniform log-Sobolev inequality
\eqref{eq:uniform-LSI} holds with constant $L_*$. Then for every $x\in\R^d$, $t>0$, and Borel set $E\subseteq\R^d$,
\begin{equation}\label{eq:iso}
 J\bigl(a_{P_t^x}(E)\bigr)
 \leq 3\sqrt{L_*(1+KL_*)}\,\operatorname{Per}_{P_t^x}(E).
\end{equation}
\end{theorem}

As an important consequence of the Gaussian-type isoperimetric inequality,
the next result shows that the transition laws $P_t^x$
satisfies $L^q$ Poincar\'e inequalities for every $1\leq q<\infty$.

\begin{corollary}\label{cor:uniform-cheeger}
Under the assumptions of Theorem~\ref{thm:iso}, for any $t>0,x\in \R^d$
and for every $1\leq q<\infty$, the probability measure $P_t^x$
satisfies an $L^q$ Poincar\'e inequality with constant $C_q(P_t^x)$ satisfying
\begin{equation}\label{eq:uniform-cheeger}
 \sup_{x\in\R^d,\,t>0} C_q(P_t^x)
 \leq 6q\sqrt{\frac{L_*(1+KL_*)}{\log 2}}.
\end{equation}
\end{corollary}

\subsection{Exponential \texorpdfstring{$L^1$}{L1} gradient estimates and
\texorpdfstring{$W_p$}{Wp} contraction for \texorpdfstring{$1\leq p\leq\infty$}{1 <= p <= infinity}}\label{subsec:endpoint}

The reverse transport inequality \eqref{eq:renyi-points}
bounds the gradient of $x\mapsto P_t\mathbf1_E(x)$
in terms of the same function $J$ as in \eqref{eq:iso}.
Combining the two estimates gives a common contraction rate
for all Wasserstein distances.

\begin{theorem}\label{thm:Winfty}
Suppose that \eqref{eq:semiconvex} holds.
Assume that the transition laws $P_t^x$ satisfy the uniform log-Sobolev inequality \eqref{eq:uniform-LSI} with constant $L_*$.
Set $M_*=7(1+KL_*)$. For every bounded Lipschitz function $f$ and $t>0$,
\begin{equation}\label{eq:decaying-L1}
 |\nabla P_tf|\leq M_*e^{-t/L_*}P_t|\nabla f|.
\end{equation}
Consequently, for every $1\leq p\leq\infty$,
all probability measures $\nu,\eta$ with $W_p(\nu,\eta)<\infty$, and $t\geq0$,
\begin{equation}\label{eq:all-Wp}
 W_p(\nu P_t,\eta P_t)\leq M_*e^{-t/L_*}W_p(\nu,\eta).
\end{equation}
Under Assumption~\ref{ass:U}, both constants are independent of $p$ and the dimension.
\end{theorem}

\begin{remark}
At temperature $\tau>0$, the time change
in Remark~\ref{rem:temperature} gives \eqref{eq:all-Wp} for $P_{t,\tau}$
with prefactor $7(1+K L_{*,\tau}/\tau)$ and rate $\tau/L_{*,\tau}$,
where $L_{*,\tau}$ is given by \eqref{eq:temperature-LSI-constant}.
\end{remark}

The next proposition establishes the converse of Theorem~\ref{thm:Winfty} under the lower Hessian bound on $U$, showing that the uniform log-Sobolev inequality
is necessary for exponential contraction in $W_\infty$.

\begin{proposition}\label{prop:converse-LSI}
Assume \eqref{eq:semiconvex} holds. The following statements are equivalent:
\begin{enumerate}[label=\textup{(\roman*)}]
  \item $\sup_{x\in\R^d,\,t>0}\CLS(P_t^x)<\infty$.
  \item There exist $M\geq1$ and $\lambda>0$
    such that $|\nabla P_tf|\leq Me^{-\lambda t}P_t|\nabla f|$ for all bounded Lipschitz $f$ and all $t>0$.
  \item For some $M\geq1$ and $\lambda>0$, $W_\infty(P_t^x,P_t^y)\leq Me^{-\lambda t}|x-y|$ for all $x,y\in\R^d$ and $t>0$.
\end{enumerate}
The constants in \textup{(ii)} and \textup{(iii)} can be taken to be the same,
and either estimate implies
\begin{equation}\label{eq:converse-LSI}
 \CLS(P_t^x)\leq \frac{M^2}{\lambda}(1-e^{-2\lambda t}).
\end{equation}
\end{proposition}

\subsection{Improved contraction rates via the Poincar\'e inequality}\label{subsec:refined}
In this section, we show that, for the same choice of $\delta$,
the uniform Poincar\'e inequality in Theorem~\ref{thm:uniform-PIq}
yields exponential decay rates in $W_2$ and relative entropy that improve upon
those obtained from the uniform log-Sobolev inequality in Theorem~\ref{thm:Winfty}
and Corollary \ref{cor:LSI-KL} by a factor of at least $1+KR^2$.

\begin{theorem}
\label{thm:Lq-Wr}
Suppose Assumption~\ref{ass:U} holds. For any $\delta>0$, let $A_2=A_2(\delta)$ be as in \eqref{eq:Lq-PI-constantq} and set
\begin{equation}\label{eq:AqMq}
 \mathcal A_2=A_2^2,\qquad M_2=C(K,\mathcal A_2),\qquad
 \lambda_2=1/\mathcal A_2.
\end{equation}
Then, for every bounded Lipschitz $f$ and every $t\geq0$,
\begin{equation}\label{eq:Lq-decaying-gradient}
 |\nabla P_tf|\leq M_2e^{-\lambda_2 t}
                       \bigl(P_t|\nabla f|^2\bigr)^{1/2}.
\end{equation}
At $t=0$, both gradient norms in \eqref{eq:Lq-decaying-gradient} denote the pointwise local slope of $f$.
As a consequence of Kuwada's duality \cite{Kuwada},
for all $\nu,\eta\in\cP_2(\R^d)$ and $t\geq0$,
\begin{equation}\label{eq:Lq-Wr}
 W_2(\nu P_t,\eta P_t)
 \leq M_2e^{-\lambda_2 t} W_2(\nu,\eta).
\end{equation}
\end{theorem}

The $L^2$ gradient estimate in Theorem~\ref{thm:Lq-Wr}
also yields a log-Harnack inequality and a reverse transport inequality
in relative entropy with an improved long-time decay rate $2/\mathcal A_2$.
In comparison, the rate in Corollary~\ref{cor:LSI-KL} is $2/L_*$.

\begin{theorem}
\label{thm:PI-KL}
Suppose Assumption~\ref{ass:U} holds. For every bounded Borel function $f$ with $\inf f>0$,
the log-Harnack inequality holds:
\begin{equation}\label{eq:log-Harnack-main}
 P_t\log f(x)\leq\log P_tf(y)
       +  \frac{C(K,\mathcal A_2)^2}{2\mathcal A_2(e^{2t/\mathcal A_2}-1)}|x-y|^2 \text{ for all } x, y\in \R^d, t>0
\end{equation}
Moreover, for all $\nu,\eta\in\cP_2(\R^d)$,
\begin{equation}\label{eq:KL-measures}
 H(\nu P_t\mid\eta P_t)
 \leq \frac{C(K,\mathcal A_2)^2}{2\mathcal A_2(e^{2t/\mathcal A_2}-1)}W_2(\nu,\eta)^2,
 \qquad t>0.
\end{equation}
In particular,
\begin{equation}\label{eq:KL-points}
 H(P_t^x\mid P_t^y)
 \leq \frac{C(K,\mathcal A_2)^2}{2\mathcal A_2(e^{2t/\mathcal A_2}-1)}|x-y|^2,
\text{ for all } x, y\in \R^d, t>0.
\end{equation}
\end{theorem}

\begin{remark}
For the same choice of $\delta$,
the ratio of the decay rate in \eqref{eq:Lq-Wr} (or \eqref{eq:KL-measures})
to that in \eqref{eq:all-Wp} (or \eqref{eq:LSI-KL}) satisfies
\[
 \frac{L_*}{A_2^2}\geq 1+b_K(\delta)R^2\geq 1+KR^2
\]
by \eqref{eq:constants-LSI-comparison} and \eqref{eq:constants-LSI}.
\end{remark}

\begin{remark}\label{rem:OU-example}
We comment on the optimality of the contraction estimates in the setting
of the Ornstein-Uhlenbeck process where $U(z)=\alpha|z|^2/2$ with $\alpha>0$. This potential satisfies Assumption~\ref{ass:U} with $K=0$, $m=\alpha$, and $R=0$.
The transition laws are
\[
 P_t^x=\mathcal N\left(e^{-\alpha t}x,
                  \frac{1-e^{-2\alpha t}}{\alpha}\Id\right).
\]
Hence
\begin{equation}\label{eq:OU-KL}
H(P_t^x\mid P_t^y)
 =\frac{\alpha}{2(e^{2\alpha t}-1)}|x-y|^2
 \sim\frac{|x-y|^2}{4t}\quad \text{ as } t\downarrow 0.
\end{equation}
In view of \eqref{eq:KL-points} with $C(0, \mathcal{A}_2) = \sqrt{e}$
from \eqref{eq:D}, our contraction bound gives
\begin{equation}\label{eq:OU-KL2}
 H(P_t^x\mid P_t^y)
 \leq\frac{e |x-y|^2}{4t}\quad \text{ as } t\downarrow 0.
\end{equation}
The general bound captures the $t^{-1}$ short-time behavior,
with a leading coefficient a factor $e$ larger than the sharp coefficient $1/4$. The sharp short-time coefficient $1/4$ can nevertheless be recovered
from an alternative refined estimate using Lemma \ref{lem:gradient-log-Harnack}
(see \eqref{eq:short-entropy} in Remark \ref{rem:Hrefine}). For the long-time comparison, letting $\delta\downarrow0$
in \eqref{eq:Lq-PI-constantq} gives $\mathcal A_2\to 1/\alpha$ by \eqref{eq:AqMq}. Thus \eqref{eq:KL-points} recovers the exact decay rate $2\alpha$ in \eqref{eq:OU-KL}.

\end{remark}

\section{Preliminaries}\label{sec:preliminaries}
In this section, we collect some useful preliminary results to be used
in the proofs of the main theorems. We begin by showing that any non-convex potential $U$ satisfying
Assumption~\ref{ass:U} admits a strongly convex reference potential
whose difference from $U$ is bounded.

\begin{lemma}
\label{lem:convexification}
Under Assumption~\ref{ass:U}, for all $z,w\in\R^d$,
\begin{equation}\label{eq:additive-convexity}
 U(w)\geq U(z)+\ip{\nabla U(z)}{w-z}
                  +\frac m2|w-z|^2-B_0.
\end{equation}
There exists a continuous $m$-strongly convex function $V$ on $\R^d$ such that
\begin{equation}\label{eq:bounded-perturbation}
 0\leq U-V\leq B_0,
\end{equation}
where $B_0$ is defined in \eqref{eq:reference-constants}. Moreover, for any $\varepsilon>0$, there exists a $C^\infty$ $m$-strongly
convex function $V_\varepsilon$ on $\R^d$ such that
\begin{equation}\label{eq:bounded-pert2}
 \varepsilon/2\leq U-V_\varepsilon\leq B_0 + \varepsilon.
\end{equation}
\end{lemma}

\begin{proof}
Let $v=w-z$, $r=|v|$, and first suppose $r>0$. Segment integration gives
\[
 U(w)-U(z)-\ip{\nabla U(z)}v
 =\int_0^1\ip{\nabla U(z+qv)-\nabla U(z)}v\dd q.
\]
The integrand is bounded below by $-Kqr^2$ for all $q\in[0,1]$,
and by $mqr^2$ whenever $qr\geq R$. If $r\geq R$, splitting at $q=R/r$ gives the lower bound
\[
 -\frac K2R^2+\frac m2(r^2-R^2)
 =\frac m2r^2-B_0.
\]
If $r<R$, the lower bound $-Kr^2/2$ is at least $mr^2/2-B_0$. The case $r=0$ is immediate.
This proves \eqref{eq:additive-convexity}.

We define $F(z)=U(z)-m|z|^2/2$, and let $\overline{F}$ be the supremum
of all affine functions bounded above by $F$. By \eqref{eq:additive-convexity}, for each $z$ the affine function
\[
 w\longmapsto F(z)+\ip{\nabla F(z)}{w-z}-B_0
\]
is such a minorant of $F$.
Evaluating at $w=z$ shows $F-B_0\leq \overline{F}\leq F$.
In particular, $\overline{F}$ is a convex function, hence continuous on $\R^d$. Now define $V(z)=\overline{F}(z)+m|z|^2/2$.
Then $V$ satisfies the bound \eqref{eq:bounded-perturbation}.

By \cite[Theorem 1]{azagra2013global}, for any $\varepsilon>0$,
there exists a $C^\infty$ convex function $F_\varepsilon$ on $\R^d$ such that $\overline{F}-\varepsilon/2\leq F_{\varepsilon} \leq \overline{F}$.
Then the $m$-convex function
$V_\varepsilon(z) := F_{\varepsilon}(z) + m |z|^2/2 - \varepsilon/2$
is $C^\infty(\R^d)$ and satisfies \eqref{eq:bounded-pert2}.
\end{proof}

Building on Lemma~\ref{lem:convexification},
the next lemma constructs a coupling with uniformly bounded displacement
between the target Langevin diffusion \eqref{eq:sde} and a Langevin diffusion
with a strongly convex potential.

\begin{lemma}
\label{lem:reference-coupling}
Suppose Assumption~\ref{ass:U} holds, and suppose $V\in C^2(\R^d)$
satisfies $\nabla^2V\succeq m\Id$ and \eqref{eq:bounded-perturbation}. Let $Q_t^x$ be the transition law of
\[
 \dd Y_t^x=-\nabla V(Y_t^x)\dd t+\sqrt2\dd B_t,
 \qquad Y_0^x=x.
\]
Then
\begin{equation}\label{eq:reference-PI}
 \CP(Q_t^x)\leq\CLS(Q_t^x)
             \leq\frac{1-e^{-2mt}}m\leq\frac1m.
\end{equation}
Moreover, the synchronous coupling of $X_t^x$ and $Y_t^x$ satisfies
\begin{equation}\label{eq:reference-distance}
 |X_t^x-Y_t^x|^2\leq D_0^2(1-e^{-2mt})\leq D_0^2
 \qquad\text{almost surely},\quad t\geq0,
\end{equation}
where $D_0^2=\frac{2B_0}{m}$.
\end{lemma}

\begin{proof}
For a bounded $C^1$ function $f$ with bounded gradient, it follows
from strong convexity of $V$, $|\nabla Q_tf|\leq e^{-mt}Q_t|\nabla f|$.
For a test $g$ in this class with $\inf g>0$, an application of Cauchy--Schwarz inequality gives
\[
 \frac{|\nabla Q_tg|^2}{Q_tg}
 \leq e^{-2mt}Q_t\left(\frac{|\nabla g|^2}{g}\right).
\]
Therefore applying the entropy interpolation used in Lemma~\ref{lem:finite-LSI},
with $e^{2Kt}$ replaced by $e^{-2mt}$, we obtain $\CLS(Q_t^x)\leq(1-e^{-2mt})/m$.

Define $W=U-V$. Combining \eqref{eq:additive-convexity}
with the strong convexity inequality for $V$ yields
\begin{align*}
 \ip{\nabla U(z)-\nabla V(w)}{z-w}
 &\geq m|z-w|^2-B_0+W(z)-W(w)\\
 &\geq m|z-w|^2-2B_0.
\end{align*}
The noise cancels in the synchronous coupling, so
\[
 \frac{\dd}{\dd t}|X_t^x-Y_t^x|^2
 \leq-2m|X_t^x-Y_t^x|^2+4B_0.
\]
Since the initial difference is zero, Gr\"onwall's inequality
gives \eqref{eq:reference-distance}, with $D_0^2=2B_0/m$.

\end{proof}

\begin{remark}\label{rem:veps}
For a $C^\infty$ $m$-strongly convex function $V_\varepsilon$
satisfying \eqref{eq:bounded-pert2}, applying the same argument
with $\sup(U-V_\varepsilon)-\inf(U-V_\varepsilon) \leq B_0+\varepsilon$
gives $|X_t^x-Y_t^x|^2\leq (D_0^{\varepsilon})^2 = 2(B_0+\varepsilon)/m$.
\end{remark}

In the next lemma, we collect some short-time gradient bounds and variance bounds
for the semigroup $P_t$ associated to Langevin diffusion \eqref{eq:sde}.

\begin{lemma}
\label{lem:semigroup}
Assume that $U\in C^2(\R^d)$ satisfies \eqref{eq:semiconvex}. For every bounded Lipschitz $f$, every $t>0$ and $x\in\R^d$,
\begin{equation}\label{eq:L1-gradient}
 |\nabla P_tf(x)|\leq e^{Kt}P_t|\nabla f|(x).
\end{equation}
In particular,
\begin{equation}\label{eq:curvature-gradient}
 |\nabla P_tf(x)|^2\leq e^{2Kt}P_t|\nabla f|^2(x).
\end{equation}
In addition,
\begin{equation}\label{eq:variance-identity}
 P_t(f^2)(x)-(P_tf)^2(x)
 =2\int_0^t P_r\left[|\nabla P_{t-r}f|^2\right]\dd r.
\end{equation}
Consequently,
\begin{align}
 \Var_{P_t^x}(f)
   &\leq \Phi_K(t)P_t|\nabla f|^2(x), \label{eq:finite-PI}\\
 |\nabla P_tf|^2
   &\leq b_K(t)\bigl[P_t(f^2)-(P_tf)^2\bigr].
       \label{eq:reverse-PI}
\end{align}
\end{lemma}

\begin{proof}
First take $f$ bounded $C^1$ with bounded gradient. By differentiating the Langevin flow with respect to the initial condition $x$,
its Jacobian $J_r^x := \nabla_x X_r^x$ solves the ODE
\[
 \frac{\dd}{\dd r}J_r^x=-\nabla^2U(X_r^x)J_r^x,
 \qquad J_0^x=\Id.
\]
For every vector $v \in \R^d$,
\[
 \frac{\dd}{\dd r}|J_r^xv|^2
 \leq 2K|J_r^xv|^2.
\]
Therefore $\|J_r^x\|\leq e^{Kr}$. Moreover, by \eqref{eq:semiconvex}, the synchronous coupling satisfies
\[
 |X_r^x-X_r^y|\leq e^{Kr}|x-y|.
\]
For every bounded Lipschitz function $f$ and every $r>0$,
Rademacher's theorem and the absolute continuity of $P_r^x$ imply that $f$
is differentiable at $X_r^x$ almost surely. Since the difference quotients of $f(X_r^x)$
with respect to $x$ are bounded by $e^{Kr}\Lip(f)$,
the chain rule and the dominated convergence theorem yield
\[
 \nabla P_rf(x)
 =\E[(J_r^x)^\mathsf T\nabla f(X_r^x)].
\]
Taking norms and using the bound on $\|J_r^x\|$ gives \eqref{eq:L1-gradient}.
The estimate \eqref{eq:curvature-gradient} then follows from the Cauchy--Schwarz inequality.

The identity \eqref{eq:variance-identity} follows directly from \cite[Eq.~(3.1.21)]{BGLbook} and that the carr\'e-du-champ operator
of Langevin diffusion is $\Gamma(f) = |\nabla f|^2$.
To see the upper bound \eqref{eq:finite-PI}, an application
of \eqref{eq:curvature-gradient} to $P_{t-r}f$ and the positivity of $P_r$ leads to
\[
 P_r|\nabla P_{t-r}f|^2
 \leq e^{2K(t-r)}P_t|\nabla f|^2,
\]
which gives \eqref{eq:finite-PI} after integrating the bound above on $[0,t]$. For the reverse bound \eqref{eq:reverse-PI},
applying \eqref{eq:curvature-gradient} to $P_{t-r}f$ at time $r$, one obtains
\[
 |\nabla P_tf|^2
 \leq e^{2Kr}P_r|\nabla P_{t-r}f|^2.
\]
Thus the right-hand side of \eqref{eq:variance-identity} is at least
\[
 2\int_0^t e^{-2Kr}\dd r\,|\nabla P_tf|^2
 =b_K(t)^{-1}|\nabla P_tf|^2,
\]
which implies \eqref{eq:reverse-PI}.
\end{proof}

We also recall Kuwada's gradient--transport duality \cite[Theorem~2.2]{Kuwada}
for $P_t$ in the Euclidean setting.

\begin{proposition}
\label{prop:Kuwada}

Assume \eqref{eq:semiconvex}. For $1\leq p\leq\infty$, a fixed $t>0$, and $C>0$,
the following statements are equivalent:

(i) For all probability measures $\nu,\eta$ with $W_p(\nu,\eta)<\infty$,

\[
 W_p(\nu P_t,\eta P_t)\leq C W_p(\nu,\eta).
\]

(ii) For every bounded Lipschitz $f$ and every $x\in\R^d$,
\[
 |\nabla P_tf(x)| \leq C\|\nabla f\|_{L^q(P_t^x)},
\]
where $q$ is the H\"older conjugate of $p$
and $L^\infty(P_t^x)$ uses the essential supremum when $p=1$. For $p=\infty$ we have $q=1$. It suffices to test \textup{(i)} on pairs of point masses \cite[Lemma~3.3]{Kuwada}.
\end{proposition}

The following lemma provides short-time comparisons between transition laws from different deterministic initial conditions.

\begin{lemma}
\label{lem:chi-Harnack}
Assume $U$ satisfies \eqref{eq:semiconvex}. For every $\delta>0$ and any $z,w\in\R^d$,
\begin{equation}\label{eq:chi-Harnack}
 1+\chi^2(P_\delta^z\mid P_\delta^w)
 \leq\exp\left(b_K(\delta)|z-w|^2\right).
\end{equation}
Moreover, for $\alpha>1$, $\delta>0$, and $z,w\in\R^d$,
\begin{equation}\label{eq:kernel-Lp-ratio}
 \left\|\frac{\dd P_\delta^z}{\dd P_\delta^w}
                       \right\|_{L^\alpha(P_\delta^w)}
 \leq \exp\left(\frac{\alpha-1}{2}
                         b_K(\delta)|z-w|^2\right).
\end{equation}
\end{lemma}

\begin{proof}
The bounds \eqref{eq:chi-Harnack} and \eqref{eq:kernel-Lp-ratio} are obvious if $z=w$. Suppose $z\neq w$.
Let $r_0=|z-w|$ and define
\[
 I_\delta=\int_0^\delta e^{-2Kt}\dd t,\qquad
 q_t=\frac{r_0e^{-Kt}}{I_\delta}.
\]
On a common probability space with Wiener measure $\Pp$,
let $X_t$ solve \eqref{eq:sde} starting from $z$
and let $Y_t$ solve the following controlled SDE starting from $w$:
\[
 \dd Y_t=-\nabla U(Y_t)\dd t+\sqrt2\dd B_t+v_t\dd t,
 \qquad
 v_t=
 \begin{cases}
 q_t\dfrac{X_t-Y_t}{|X_t-Y_t|}, & t<\tau_c,\\
 0, & t\geq\tau_c,
 \end{cases}
\]
where $\tau_c := \inf \{t>0 |  X_t = Y_t\}$ is the first hitting time.
After the hitting time, we set $Y_t=X_t$ and $v_t=0$ for all $t>\tau_c$. The controlled SDE is constructed up to the hitting time
and the extra drift $v_t$ is uniformly bounded on $[0,\delta]$. Up to the hitting time $\tau_c$, it follows
from the condition \eqref{eq:one-sided} that
\[
 \frac{\dd}{\dd t}|X_t-Y_t|\leq K|X_t-Y_t|-q_t.
\]
Multiplication by $e^{-Kt}$ and integration
on $[0,\delta]$ imply that $|X_\delta-Y_\delta|$ = 0. Therefore $\tau_c\leq\delta$. Let us define $\theta_t=v_t/\sqrt2$ and
\[
 Z=\exp\left(
   -\int_0^\delta\theta_t\cdot\dd B_t
   -\frac12\int_0^\delta|\theta_t|^2\dd t\right).
\]
Then we have
\begin{equation} 
  \label{eq:theta}
   \int_0^\delta|\theta_t|^2\dd t
 \leq \frac12\int_0^\delta q_t^2\dd t
 =\frac{r_0^2}{2I_\delta}
 =b_K(\delta)r_0^2.
\end{equation}
As a result of Girsanov's theorem since Novikov's condition holds
by \eqref{eq:theta}, under $\dd\Qq=Z\dd\Pp$,
$\tilde{B}_t = B_t + \int_0^t \theta_s ds$ is a Brownian motion. Therefore $Y_t$ has the same distribution as the solution
to the uncontrolled SDE \eqref{eq:sde} starting from $w$. In particular, $X_\delta=Y_\delta$ has law $P_\delta^z$ under $\Pp$
and law $P_\delta^w$ under $\Qq$.
Then it follows from the data-processing inequality that
\[
 1+\chi^2(P_\delta^z\mid P_\delta^w)
 \leq \E_{\Qq}\left[\left(\frac{\dd\Pp}{\dd\Qq}\right)^2\right]
 =\E_{\Pp}[Z^{-1}].
\]
Finally, notice that
\[
 Z^{-1}
 =\exp\left(\int_0^\delta\theta_t\cdot\dd B_t
            -\frac12\int_0^\delta|\theta_t|^2\dd t\right)
   \exp\left(\int_0^\delta|\theta_t|^2\dd t\right).
\]
Since the first exponential on the right side is a martingale,
taking expectation in the above and using the bound \eqref{eq:theta}, we obtain
\[
\E_{\Pp}[Z^{-1}] \leq  \exp(b_K(\delta)r_0^2).
\]
This completes the proof of \eqref{eq:chi-Harnack}. Applying the same argument above with $\alpha>1$ yields
\[
 \int\left(\frac{\dd P_\delta^z}{\dd P_\delta^w}\right)^\alpha
                                      \dd P_\delta^w
 \leq \E[Z^{1-\alpha}]
 \leq \exp\left(\frac{\alpha(\alpha-1)}2
                              b_K(\delta)|z-w|^2\right),
\]
which proves \eqref{eq:kernel-Lp-ratio}.
\end{proof}

\section{Proofs of uniform Poincar\'e and log-Sobolev inequalities}
\label{sec:proof-PI}

\subsection{Proof of the uniform Poincar\'e inequality}

Notice that the Poincar\'e bound \eqref{eq:finite-PI}
for the transition laws $P_t^x$ in Lemma \ref{lem:semigroup} is only effective
for finite time since $\Phi_K(t)$ diverges as $t\uparrow\infty$.
On the contrary, the transition laws $Q_t^x$ of the reference diffusion corresponding to an $m$-strongly convex potential
satisfy a time-uniform Poincar\'e inequality \eqref{eq:reference-PI}. Building upon a coupling between the two diffusion processes with bounded displacement,
guaranteed by Lemma \ref{lem:reference-coupling}, we will show in the sequel
that we can transfer the time-uniform Poincar\'e inequality from $Q_t^x$ to $P_t^x$. We summarize such a transfer result in Lemma \ref{lem:PI-transferq} below.
The proof adapts the mean-comparison and mixture-decomposition arguments
of \cite{schlichting2019poincare} and \cite{CCNW}
for proving $L^2$ Poincar\'e inequalities of mixture probability measures.
As in these works, we control differences of component means in $L^2$
by a $\chi^2$-divergence using \eqref{eq:chi-Harnack}.

To state the transfer estimate, we fix $\delta>0$ and $D\geq0$, and set
\[
 E_{2,D}=\exp\left(\frac{b_K(\delta)D^2}{2}\right).
\]
In particular, $E_{2,D_0}=E_2(\delta)$ with the notation of \eqref{eq:Edelta}.
Recall that $C_2(\nu)=\sqrt{\CP(\nu)}$.
\begin{lemma}
\label{lem:PI-transferq}
Assume $U$ satisfies \eqref{eq:semiconvex}.
Let $\eta,\nu$ be probability measures on $\R^d$,
and suppose $\nu$ satisfies a Poincar\'e inequality with $\CP(\nu)<\infty$. If there is a coupling $\gamma$ of $\eta,\nu$ supported on $\{(z,w):|z-w|\leq D\}$,
then for any $\delta>0$, $\eta P_\delta$ satisfies a Poincar\'e inequality with
\begin{equation}\label{eq:PI-transfer}
 C_2(\eta P_\delta)
 \leq E_{2,D} \left(\sqrt{\Phi_K(\delta)}+ e^{K\delta} C_2(\nu)\right).
\end{equation}
\end{lemma}

\begin{proof}
First, by \eqref{eq:chi-Harnack}, for $\gamma$-almost every $(z,w)$,
the density ratio $r_{w,z}=\dd P_\delta^w/\dd P_\delta^z$ satisfies
\begin{equation}\label{eq:transfer-kernel-ratio}
 \|r_{w,z}\|_{L^2(P_\delta^z)}
 =\bigl(1+\chi^2(P_\delta^w\mid P_\delta^z)\bigr)^{1/2}\leq E_{2,D}.
\end{equation}
Take $f\in C_c^\infty(\R^d)$ and set $g=P_\delta f$ and $\mu=\eta P_\delta$. Centering $f$ under $P_\delta^z$ and using Cauchy--Schwarz,
we obtain from \eqref{eq:finite-PI} that
\begin{equation}\label{eq:transfer-mean}
 \begin{aligned}
 |g(w)-g(z)|
 &=\left|\int(f-g(z))r_{w,z}\dd P_\delta^z\right|\\
 & = \left|\int(f-g(z))(r_{w,z} - 1)\dd P_\delta^z\right|\\
 &\leq 
\sqrt{\Var_{P_\delta^z}(f)}
\,\|r_{w,z}-1\|_{L^2(P_\delta^z)}\\
 &\leq \sqrt{\Phi_K(\delta)} \sqrt{E_{2,D}^2-1}
                    \bigl(P_\delta|\nabla f|^2(z)\bigr)^{1/2}.
 \end{aligned}
\end{equation}
Likewise, by the gradient bound \eqref{eq:L1-gradient} at $w$
and the same Cauchy--Schwarz argument together with \eqref{eq:transfer-kernel-ratio}, we have
\begin{equation}\label{eq:gradgq}
 \begin{aligned}
 |\nabla g(w)|
 &\leq e^{K\delta}P_\delta|\nabla f|(w)\\
 &\leq e^{K\delta}E_{2,D}
                    \bigl(P_\delta|\nabla f|^2(z)\bigr)^{1/2}.
 \end{aligned}
\end{equation}
Since the mean minimizes squared error, integrating the squares of the last two estimates against $\gamma$ and using the Poincar\'e inequality for $\nu$ yields
\[
\begin{aligned}
\sqrt{\Var_\eta(g)}
&\leq \|g(z)-\nu g\|_{L^2(\gamma)}\\
&=\|g(z)-g(w)+g(w)-\nu g\|_{L^2(\gamma)}\\
&\leq \|g(z)-g(w)\|_{L^2(\gamma)}
+\|g(w)-\nu g\|_{L^2(\gamma)}\\
&=\|g(z)-g(w)\|_{L^2(\gamma)}
+\sqrt{\Var_\nu(g)}\\
&\leq \|g(z)-g(w)\|_{L^2(\gamma)}
+C_2(\nu)\|\nabla g\|_{L^2(\nu)}\\
&\leq \left(\sqrt{(E_{2,D}^2-1)\Phi_K(\delta)}
 +E_{2,D}e^{K\delta}C_2(\nu)\right)(\mu|\nabla f|^2)^{1/2}.
\end{aligned}
\]
Since $\mu=\eta P_\delta$ and $g=P_\delta f$,
we have from the law of total variance that
\[
\Var_{\mu}(f) = \int \Var_{P_{\delta}^z}(f) \eta(dz) + \Var_{\eta}(g).
\]
Combining the last two displays with \eqref{eq:finite-PI}, we obtain
\[
\begin{aligned}
 \Var_\mu(f)
 &\leq \left[\Phi_K(\delta)+\left(\sqrt{(E_{2,D}^2-1)\Phi_K(\delta)}
       +E_{2,D}e^{K\delta}C_2(\nu)\right)^2\right]\mu|\nabla f|^2\\
 &\leq E_{2,D}^2\left(\sqrt{\Phi_K(\delta)}
       +e^{K\delta}C_2(\nu)\right)^2\mu|\nabla f|^2.
\end{aligned}
\]
Since $\mu = \eta P_\delta$ has a continuous and strictly positive density for every $\delta>0$, a standard approximation argument
implies that the preceding estimate holds for $f\in H^1(\mu)$, which gives \eqref{eq:PI-transfer}.
\end{proof}

With the lemmas above, we are now ready to prove Theorem \ref{thm:uniform-PIq}.

\begin{proof}[Proof of Theorem \ref{thm:uniform-PIq}]
First by Lemma \ref{lem:convexification}, $U$ admits a $C^2$, $m$-strongly
convex reference potential $V_\varepsilon$ satisfying \eqref{eq:bounded-pert2}.
Let $Q^{x,\varepsilon}_t$ be the Langevin diffusion semigroup
associated to the convex potential $V_\varepsilon$. For $t>\delta$, we suppress the dependence on $x$ and set
\[
 \eta=P_{t-\delta}^x,\qquad \nu_\varepsilon=Q_{t-\delta}^{x, \varepsilon}.
\]
Thanks to Lemma~\ref{lem:reference-coupling} and Remark \ref{rem:veps},
there exists a coupling $\gamma$ of $\eta$
and $\nu_\varepsilon$ supported on $|z-w|\leq D_0^{\varepsilon}$
where $D_0^{\varepsilon}=\sqrt{2(B_0+\varepsilon)/m}$.
Moreover, from Lemma \ref{lem:reference-coupling},
$\nu_\varepsilon$ satisfies a uniform Poincar\'e inequality with the bound
\[C_2(\nu_\varepsilon)\leq
       \sqrt{\frac{1-e^{-2m(t-\delta)}}m} \leq \frac1{\sqrt m}.
\]
Applying Lemma~\ref{lem:PI-transferq} with $D=D_0^\varepsilon$
and letting $\varepsilon \rightarrow 0$
so that $D_0^\varepsilon \rightarrow D_0$, we obtain that
\[
 C_2(P_t^x)
 \leq E_2(\delta)\left(\sqrt{\Phi_K(\delta)}
                       +\frac{e^{K\delta}}{\sqrt m}\right)
 =A_2(\delta).
\]
Equivalently, for every bounded Lipschitz $f$,
\begin{equation}
 \Var_{P_t^x}(f)=\|f-\eta P_\delta f\|_{L^2(\eta P_\delta)}^2
 \leq A_2^2(\delta)\,P_t|\nabla f|^2(x).
\end{equation}
For $0<t\leq\delta$, the finite-time estimate \eqref{eq:finite-PI}
gives the same bound because $\Phi_K(t)\leq\Phi_K(\delta)$ and $E_2(\delta)\geq1$.
\end{proof}

\subsection{Uniform log-Sobolev inequality}\label{subsec:proof-LSI}

The reference coupling gives a transport-entropy inequality with an additive constant. A pointwise comparison of kernel entropies then transfers the local
log-Sobolev inequalities to a defective inequality for the mixture. Finally, the uniform Poincar\'e bound removes the defect through Rothaus's lemma.

We first recall a classical finite-time local logarithmic Sobolev inequality
under a lower curvature bound of the semigroup which is implied
by the global lower Hessian bound on $U$.
\begin{lemma}\label{lem:finite-LSI}
Assume $U$ satisfies \eqref{eq:semiconvex}.
For every $t>0$, $x\in\R^d$, and bounded Lipschitz function $f$,
\begin{equation}\label{eq:finite-LSI}
 \Ent_{P_t^x}(f^2)\leq 2\Phi_K(t)P_t|\nabla f|^2(x).
\end{equation}
In particular,
\[\sup_{x\in \R^d} \CLS(P_t^x)\leq\Phi_K(t).\]
\end{lemma}

\begin{proof}
For a bounded $C^1$ function $g$ with bounded gradient and $\inf g>0$,
it follows from \cite[Theorem 5.5.2 (iv)]{BGLbook}
and the assumption \eqref{eq:semiconvex} on $U$ that
\begin{align*}
 \Ent_{P_t^x}(g)
 \leq\frac{\Phi_K(t)}2
            P_t\left(\frac{|\nabla g|^2}{g}\right)(x).
\end{align*}
For smooth $f$ with bounded gradient, take $g=f^2+\varepsilon$.
Since
\[
 \frac{|\nabla(f^2+\varepsilon)|^2}{f^2+\varepsilon}
 =\frac{4f^2|\nabla f|^2}{f^2+\varepsilon}
 \leq 4|\nabla f|^2,
\]
integrating above against $P_t^x$ and letting $\varepsilon\downarrow0$
proves \eqref{eq:finite-LSI} for smooth $f$.
The same estimate \eqref{eq:finite-LSI} extends trivially
by a density argument to bounded Lipschitz $f$ and $f\in H^1(P_t^x)$.
\end{proof}

\begin{lemma}
\label{lem:coarse-coupling}
Suppose Assumption~\ref{ass:U} holds. Let $X^z_t$ and $X^w_t$ be the solutions of the SDE \eqref{eq:sde}
with the same Brownian motion. Then the following holds almost surely for $t>0$:
\begin{equation}\label{eq:coarse-coupling}
 |X_t^z-X_t^w|\leq\max\{R,e^{-mt}|z-w|\}.
\end{equation}

\end{lemma}

\begin{proof}
Define $D_t=X_t^z-X_t^w$ and the distance $r_t=|D_t|$. Then
\[
 \frac{\dd}{\dd t}r_t^2
 =-2\langle \nabla U(X_t^z)-\nabla U(X_t^w), D_t\rangle 
 \leq-2mr_t^2 \quad\text{when }r_t\geq R.
\]
For $R>0$, the distance process $r_t$ cannot escape the centered ball of radius $R$,
because the derivative at its boundary $r = R$ is negative. Until that boundary is reached, Gr\"onwall's inequality gives $r_t\leq e^{-mt}r_0$.
When $R=0$, the desired estimate follows from the global dissipation of the dynamics. This completes the proof of \eqref{eq:coarse-coupling}.
\end{proof}

The next lemma provides a long-time comparison of the transition laws
of \eqref{eq:sde} starting from two different deterministic initial conditions.
\begin{lemma}
\label{lem:long-chi}
Under Assumption~\ref{ass:U}, for every $\delta>0$, $h\geq0$, and $z,w\in\R^d$,
\begin{equation}\label{eq:long-chi}
 \log\left(1+\chi^2(P_{\delta+h}^z\mid P_{\delta+h}^w)\right)
 \leq b_K(\delta)R^2+b_K(\delta)e^{-2mh}|z-w|^2.
\end{equation}
In particular, with the choice
\[
h=\frac1{2m}\log_+\left(\frac{8b_K(\delta)}m\right)
\]
we have that $\beta = b_K(\delta)e^{-2mh} \leq m/8$ and that
\begin{equation}\label{eq:long-chi-small}
 \log\left(1+\chi^2(P_{\delta+h}^z\mid P_{\delta+h}^w)\right)
 \leq b_K(\delta)R^2+\beta|z-w|^2.
\end{equation}
\end{lemma}

\begin{proof}
Let $\pi_h^{z,w}$ be the joint law of the synchronous coupling at time $h$,
starting from $z,w$. The semigroup property gives
\[
 P_{\delta+h}(z,u)=\int P_\delta(v,u)\pi_h^{z,w}(\dd v,\dd v'),
 \qquad
 P_{\delta+h}(w,u)=\int P_\delta(v',u)\pi_h^{z,w}(\dd v,\dd v').
\]
Cauchy--Schwarz, followed by integration in $u$, gives
\begin{align*}
 1+\chi^2(P_{\delta+h}^z\mid P_{\delta+h}^w)
 &\leq\int\left[1+\chi^2(P_\delta^v\mid P_\delta^{v'})\right]
                         \pi_h^{z,w}(\dd v,\dd v')\\
 &\leq\exp\left(b_K(\delta)
                 \max\{R^2,e^{-2mh}|z-w|^2\}\right)\\
 &\leq\exp\left(b_K(\delta)R^2
                      +b_K(\delta)e^{-2mh}|z-w|^2\right).
\end{align*}
Here the second inequality uses Lemmas~\ref{lem:coarse-coupling} and \ref{lem:chi-Harnack}.
Taking logarithms proves \eqref{eq:long-chi}. The definition of $h$ in \eqref{eq:constants-s} ensures $b_K(\delta)e^{-2mh}\leq m/8$.
\end{proof}

Our log-Sobolev transfer argument also uses the following defective $T_2$-transportation inequality
for a measure that admits a coupling with bounded displacement to a reference measure satisfying a log-Sobolev inequality.

\begin{lemma}
\label{lem:defective-T2}
Let $\eta,\nu\in\cP_2(\R^d)$, suppose $\CLS(\nu)\leq C_0$ for some $C_0>0$,
and let $\gamma$ be a coupling of $\eta,\nu$ supported on $\{(z,w):|z-w|\leq D\}$. For every probability measure $\mu \ll \eta$ with the Radon-Nikodym derivative $f$
such that $\mu\in\cP_2(\R^d)$, it holds that
\begin{equation}\label{eq:defective-T2}
 W_2(\mu,\eta)^2
 \leq4C_0 H(\mu \mid \eta)+8D^2.
\end{equation}
\end{lemma}

\begin{proof}
It suffices to consider $H(\mu\mid\eta)<\infty$. Let $\gamma_f$ be the tilted coupling with density $f(z)$ relative to $\gamma$,
i.e. $\gamma_f(\dd z,\dd w)=f(z)\gamma(\dd z,\dd w)$. Its marginals are $\mu=f\eta$ and $\nu_f$, and $|z-w|\leq D$ holds $\gamma_f$-almost surely.
Hence
\[
 \int |w|^2\nu_f(\dd w)
 =\iint |w|^2\gamma_f(\dd z,\dd w)
 \leq 2\int |z|^2\mu(\dd z)+2D^2<\infty.
\]
Thus $\nu_f\in\cP_2(\R^d)$. Moreover, by data processing inequality for the relative entropy,
\[
H(\nu_f\mid\nu)
 \leq H(\gamma_f\mid\gamma)= H(\mu \mid \eta).
\]
The log-Sobolev inequality for $\nu$ implies the Talagrand transportation inequality (see e.g. \cite{BGLbook}):
\[
  W_2(\nu_f,\nu)^2\leq2C_0 H(\nu_f\mid\nu).
\]
Since both $\gamma$ and $\gamma_f$ have displacement at most $D$,
we have by the triangle inequality that
\[
 W_2(\mu,\eta)
 \leq W_2(\mu,\nu_f)+W_2(\nu_f,\nu)+W_2(\nu,\eta)
 \leq2D+\sqrt{2C_0 H(\mu \mid \eta)}.
\]
Squaring and using $(u+v)^2\leq2u^2+2v^2$ proves \eqref{eq:defective-T2}.
\end{proof}

Under suitable transport and comparison bounds for the transition laws $P^z$,
the next lemma transfers a uniform log-Sobolev bound for $P^z$ to their mixture $\eta P$,
provided that the mixture satisfies a Poincar\'e inequality. The proof adapts the entropy-decomposition technique
from \cite[proof of Theorem~1--(2)]{CCNW}.

\begin{lemma}
\label{lem:LSI-transfer}
Let $\eta\in\mathcal P_2(\R^d)$ satisfy the defective transport inequality
\eqref{eq:defective-T2} for some $C_0>0$ and $D\geq0$. Let $P(\cdot, \cdot)$ be a Markov kernel
with the transition probability $P^z=P(z,\cdot)$ satisfying
\begin{equation}\label{eq:LSI-transfer-local}
 \sup_z\CLS(P^z)\leq L<\infty,
\end{equation}
and that, for some $c\geq0$ and $\beta\geq0$ such that $4\beta C_0\leq\frac12$,
\begin{equation}\label{eq:LSI-transfer-comparison}
 \log\left(1+\chi^2(P^z\mid P^w)\right)
 \leq c+\beta|z-w|^2
 \quad\text{for every }z,w\in\R^d.
\end{equation}
If the measure $\mu = \eta P$ satisfies a Poincar\'e inequality with the constant
$\CP(\mu)<\infty$, then $\mu$ satisfies a log-Sobolev inequality with the constant
\begin{equation}\label{eq:LSI-transfer}
 \CLS(\mu)\leq3L+(1+c+8\beta D^2)\CP(\mu).
\end{equation}
\end{lemma}

\begin{proof}
Let $F$ be a bounded Borel function with $0<\inf F\leq\sup F<\infty$.
We first show that $\mu=\eta P$ satisfies
\begin{equation}\label{eq:entropy-transfer-defect}
 \Ent_\mu(F)
 \leq3\int\Ent_{P^z}(F)\eta(\dd z)
                  +(2c+16\beta D^2)\E_{\mu}[F].
\end{equation}
Since both sides of the preceding inequality are homogeneous in $F$,
we assume without loss of generality that $\E_{\mu}[F]=1$. For convenience, we also define functions
\[
 a(z)=\E_{P^z}[F],\qquad
 e(z)=\Ent_{P^z}(F).
\]
Then $\E_{\eta}[a]=1$ and $a$ is bounded above and away from zero. Hence the measure $\eta_a$ defined by $d\eta_a/d\eta = a $
is a probability measure and $\eta_a\in\cP_2(\R^d)$. Thanks to \cite[Lemma~1]{CCNW},
\begin{align}
 \log\frac{a(z)}{a(w)}
 \leq \frac{e(z)}{a(z)}
       +\log\left(1+\chi^2(P^z\mid P^w)\right),
 \label{eq:kernel-entropy-comparison}
\end{align}
Let $\kappa$ be a coupling of $\eta_a$ and $\eta$. Integrating \eqref{eq:kernel-entropy-comparison} against $\kappa$
and using the assumption \eqref{eq:LSI-transfer-comparison} yields
\begin{align*}
 \Ent_\eta[a]
 &\leq \Ent_\eta[a]-\E_{\eta}[\log a]
   =\iint\log\frac{a(z)}{a(w)}\kappa(\dd z,\dd w)\\
 &\leq\E_{\eta}[e]+c+\beta\iint|z-w|^2\kappa(\dd z,\dd w),
\end{align*}
where we have also used $\E_{\eta}[\log a]\leq\log(\E_{\eta}[a])=0$
and $\int e(z)/a(z)\,(a\eta)(\dd z)=\E_{\eta}[e]$. Taking the infimum over all couplings $\kappa$ and applying the assumed
defective transport inequality \eqref{eq:defective-T2} to $\eta_a$,
together with the identity $H(\eta_a\mid\eta)=\Ent_\eta(a)$, we obtain
\[
 \Ent_\eta[a]\leq\E_{\eta}[e]+c+\beta W_2(a\eta,\eta)^2
   \leq\E_{\eta}[e]+c+4\beta C_0\Ent_\eta[a]+8\beta D^2.
\]
Since $4\beta C_0\leq1/2$, this implies
\[\Ent_\eta[a]\leq2\E_{\eta}[e]+2c+16\beta D^2.\] 
Then \eqref{eq:entropy-transfer-defect} follows directly from above and the entropy decomposition (see \cite[Eq.~(6)]{CCNW})
\[\Ent_\mu(F)=\E_{\eta}[e]+\Ent_\eta[a].\] 

Next, for a bounded $C^1$ function $f$ with bounded gradient,
applying \eqref{eq:entropy-transfer-defect} to $F=f^2+\varepsilon$, using the component log-Sobolev inequalities on $\sqrt{f^2+\varepsilon}$
and letting $\varepsilon\downarrow0$ gives the defective log-Sobolev inequality
\begin{equation}\label{eq:defective-LSI-transfer}
 \Ent_\mu(f^2)
 \leq6L\E_{\mu}[|\nabla f|^2]
                 +(2c+16\beta D^2)\E_{\mu}[f^2].
\end{equation}

Finally, we tighten the defective inequality using the Poincar\'e bound,
as in \cite[Proposition 5.1.3]{BGLbook} and \cite[Appendix~A, Proposition~1(2)]{CCNW}. In fact, by Rothaus's inequality \cite[Lemma 5.1.4]{BGLbook},
\[
 \Ent_\mu(f^2)
 \leq\Ent_\mu\bigl((f-\E_{\mu}[f])^2\bigr)+2\Var_\mu(f).
\]
The centered test function $f-\E_\mu[f]$ is also bounded $C^1$ with bounded gradient. So applying \eqref{eq:defective-LSI-transfer} to it
and using $\Var_\mu(f)\leq \CP(\mu)\E_\mu[|\nabla f|^2]$, we obtain
\[
 \Ent_\mu(f^2)
 \leq\bigl[6L+(2c+16\beta D^2+2)\CP(\mu)\bigr]
                      \E_{\mu}[|\nabla f|^2],
\]
which leads to \eqref{eq:LSI-transfer} by a density argument.
\end{proof}

We now use the lemmas above to prove Theorem~\ref{thm:uniform-LSI}.
\begin{proof}[Proof of Theorem~\ref{thm:uniform-LSI}]
As in the proof of Theorem~\ref{thm:uniform-PIq},
for each $\varepsilon>0$, let $V_\varepsilon$ be a smooth,
$m$-strongly convex reference potential satisfying \eqref{eq:bounded-pert2},
whose existence is guaranteed by Lemma~\ref{lem:convexification}.
Let $Q_t^{x,\varepsilon}$ denote the transition law
of the associated Langevin diffusion started at $x$. Fix $\delta>0$ and let $s=\delta+h$ be defined by \eqref{eq:constants-s}.
For $t>s$, we suppress the dependence on $x$ and set
\[
 \eta=P_{t-s}^x,\qquad \nu_\varepsilon=Q_{t-s}^{x, \varepsilon}.
\]
By Lemma~\ref{lem:reference-coupling} and Remark~\ref{rem:veps},
$\eta$ and $\nu_\varepsilon$ admit a coupling supported
on $|z-w|\leq D_0^\varepsilon=\sqrt{2(B_0+\varepsilon)/m}$,
and $\CLS(\nu_\varepsilon)\leq1/m$. Hence, by Lemma~\ref{lem:defective-T2},
$\eta$ satisfies the defective transport inequality \eqref{eq:defective-T2}
with $C_0=1/m$ and $D=D_0^\varepsilon$. We apply the transfer lemma with the kernel $P_s$, so that $\eta P_s=P_t^x$. Lemma~\ref{lem:finite-LSI} gives $\sup_{z\in\R^d}\CLS(P_s^z)\leq\Phi_K(s)$.
By \eqref{eq:long-chi-small} of Lemma~\ref{lem:long-chi}, this kernel satisfies \eqref{eq:LSI-transfer-comparison}
with $c=c_0=b_K(\delta)R^2$ and $\beta=b_K(\delta)e^{-2mh}$. The choice of $h$ in \eqref{eq:constants-s} ensures $4\beta/m\leq1/2$.
Theorem~\ref{thm:uniform-PIq} gives $\CP(\eta P_s)=\CP(P_t^x)\leq A_2^2(\delta)$.
Thus, applying Lemma~\ref{lem:LSI-transfer} with
\[
 C_0=\frac1m,\quad D=D_0^\varepsilon,\quad L=\Phi_K(s),
 \quad c=c_0
\]
and letting $\varepsilon\downarrow0$, we obtain, for $t>s$,
\[
 \CLS(P_t^x)\leq3\Phi_K(s)+(1+c_0+8\beta D_0^2)A_2^2(\delta)=L_*(\delta).
\]
For $0<t\leq s$, the finite-time bound instead
gives $\CLS(P_t^x)\leq\Phi_K(t)\leq\Phi_K(s)\leq L_*(\delta)$.
\end{proof}

\section{Hypercontractivity and reverse transport inequalities}\label{sec:proof-entropy}

\subsection{Hypercontractivity for transition laws}

The following estimate will be used both for the reverse transport inequality
in Theorem~\ref{thm:renyi-points} and for the isoperimetric inequality in Theorem~\ref{thm:iso}.

\begin{lemma}\label{lem:hypercontractivity}
Assume \eqref{eq:semiconvex} and \eqref{eq:uniform-LSI}.
Fix $t>0$, $y\in\R^d$ and a terminal exponent $\alpha'>1$.
Set
\[
 r(s)=1+(\alpha'-1)e^{2(t-s)/L_*},\qquad 0<s\leq t.
\]
Then for $0<u\leq t$ and every $f\in L^{\alpha'}(P_t^y)$,
\begin{equation}\label{eq:Ptuf}
   \|P_{t-u}f\|_{L^{r(u)}(P_u^y)}
 \leq \|f\|_{L^{\alpha'}(P_t^y)}.
\end{equation}
\end{lemma}

\begin{proof}
We have $r'(s)=-2(r(s)-1)/L_*$ and $r(t)=\alpha'$.
First let $f=\varepsilon+g$, where $\varepsilon>0$
and $g\in C_c^\infty(\R^d)$ is nonnegative. Note that the equality holds for $u=t$, so it suffices to consider $u<t$.
The argument adapts the proof of the comparison lemma
in \cite[Lemma 3.4]{cao2019exponential}
(see also \cite[Theorem 3.2.3]{raginsky2013concentration}). Indeed, for $u\leq s\leq t$, we define $h_s(\cdot)=P_{t-s}f(\cdot), G_s(\cdot) = h_s^{r(s)}(\cdot)$
and $Z_s(y)=P_s^y G_s = P_s^y (h_s^{r(s)}) $.
Then $\partial_s h_s=-\cL h_s$ and by the chain rule we have
\begin{align*}
 (\partial_s+\cL)G_s
 &=r'h_s^r\log h_s
   +r h_s^{r-1}(\partial_s+\cL)h_s
   +r(r-1)h_s^{r-2}|\nabla h_s|^2\\
 &=r'h_s^r\log h_s+r(r-1)h_s^{r-2}|\nabla h_s|^2,
\end{align*}
where we suppress the dependence of $r$ on $s$ and write $r = r(s)$ for simplicity. Since $\varepsilon\leq h_s\leq\|f\|_\infty$
and $|\nabla h_s|\leq e^{Kt}\|\nabla f\|_\infty$, both $(\partial_s+\mathcal L)G_s$
and $\nabla G_s$ are uniformly bounded on $[u,t]\times\R^d$. Applying It\^{o}'s formula to $G_s(X_s^y)$ and taking expectations,
we can show that that $Z_s(y)$ is absolutely continuous on $[u,t]$ and that, for almost every $s$,
\begin{equation}\label{eq:Zp}
  Z_s^{'}(y) = P_s^y ( (\partial_s+\cL)G_s) =  P_s^y(r'h_s^r\log h_s+r(r-1)h_s^{r-2}|\nabla h_s|^2). 
\end{equation}
Then
\begin{equation}\label{eq:dlogh}
\begin{aligned}
  \frac{\dd}{\dd s}\log\|h_s\|_{L^{r(s)}(P_s^y)} & = \frac{\dd}{\dd s} \left(r^{-1}\log Z_s(y)\right)\\
  & = \frac{rZ_s^{\prime}(y) -Z_s(y) \log Z_s(y) r^{\prime} }{r^2 Z_s(y)}
\end{aligned}
\end{equation}
Plugging \eqref{eq:Zp} and the identities below
\[
 \Ent_{P_s^y}(h_s^r)=rP_s^y ( h_s^r\log h_s)-Z_s(y)\log Z_s(y),
 \quad
 |\nabla h_s^{r/2}|^2=\frac{r^2}{4}h_s^{r-2}|\nabla h_s|^2,
\]
into \eqref{eq:dlogh} leads to
 \begin{equation}\label{eq:renyi-varying-norm}
 \frac{\dd}{\dd s}\log\|h_s\|_{L^{r(s)}(P_s^y)}
 =
 \frac{4(r-1)\int|\nabla h_s^{r/2}|^2\,\dd P_s^y
       +r'\Ent_{P_s^y}(h_s^r)}
      {r^2\int h_s^r\,\dd P_s^y}.
\end{equation}
The positive lower bound on $h_s$ and the gradient bound show
that $h_s^{r(s)/2}$ is bounded Lipschitz, so by \eqref{eq:uniform-LSI},
\[\Ent_{P_s^y}(h_s^r)\leq 2L_*\int|\nabla h_s^{r/2}|^2\dd P_s^y.\]
Since $r'<0$, the numerator of \eqref{eq:renyi-varying-norm} is bounded below
by $(4(r-1)+2L_*r')\int|\nabla h_s^{r/2}|^2\dd P_s^y=0$.
Integration from $u$ to $t$ therefore gives
\[
 \|P_{t-u}f\|_{L^{r(u)}(P_u^y)}
 \leq \|f\|_{L^{\alpha'}(P_t^y)}.
\]
Letting $\varepsilon\downarrow0$ gives the estimate for $g$.
For general $f$, approximate $|f|$ in $L^{\alpha'}(P_t^y)$ by nonnegative smooth functions of compact support.
Their images under $P_{t-u}$ converge in $L^1(P_u^y)$ by the semigroup property.
Fatou's lemma along an almost everywhere convergent subsequence and $|P_{t-u}f|\leq P_{t-u}|f|$ give \eqref{eq:Ptuf}.
\end{proof}

\subsection{Reverse transport inequalities for R\'enyi entropy}

\begin{proof}[Proof of Theorem~\ref{thm:renyi-points}]
Fix $x,y\in\R^d$, $t>0$, and $\alpha>1$.
Take $\alpha'=\alpha/(\alpha-1)$ and $r(s)$ as in Lemma~\ref{lem:hypercontractivity}.
For $0<u\leq t$ and $f=\varepsilon+g$ with $\varepsilon>0$
and nonnegative $g\in C_c^\infty(\R^d)$, let $\rho_u=\dd P_u^x/\dd P_u^y$.
By \eqref{eq:kernel-Lp-ratio} in Lemma~\ref{lem:chi-Harnack},
$\rho_u\in L^p(P_u^y)$ for every finite $p>1$. Let $r^\ast$ be the H\"older conjugate to $r(u)$,
i.e. $r^\ast-1=1/(r(u)-1)=(\alpha-1)e^{-2(t-u)/L_*}$.
Then it follows from the semigroup property,
H\"older's inequality and \eqref{eq:Ptuf},
\begin{equation}
\begin{aligned}\label{eq:Ptf}
 P_tf(x)&=\int \rho_u\,P_{t-u}f\dd P_u^y\\
 &\leq \|\rho_u\|_{L^{r^\ast}(P_u^y)}\|P_{t-u}f\|_{L^{r(u)}(P_u^y)}\\
 &\leq \exp\left(\frac{ r^\ast-1}{2}b_K(u)|x-y|^2\right)
       \|f\|_{L^{\alpha'}(P_t^y)},
\end{aligned}
\end{equation}
where we have used \eqref{eq:kernel-Lp-ratio} in the last inequality.

Now for any $g\in C_c^\infty(\R^d)$, we set $f_\varepsilon=(g^2+\varepsilon^2)^{1/2}$. Then $0\leq f_\varepsilon - |g|\leq \varepsilon$
and $f_\varepsilon-\varepsilon$ is smooth, nonnegative, and compactly supported. Hence applying \eqref{eq:Ptf} to $f_\varepsilon$ and using the positivity of $P_t$, we obtain
\[
 \left|\int g\rho_t\dd P_t^y\right|=|P_tg(x)|
 \leq P_tf_\varepsilon(x)\leq \exp\left(\frac{r^\ast-1}{2}b_K(u)|x-y|^2\right)\|f_\varepsilon\|_{L^{\alpha'}(P_t^y)}.
\]
Letting $\varepsilon\downarrow0$ in the above gives
\[
\left|\int g\rho_t\dd P_t^y\right|\leq \exp\left(\frac{ r^\ast-1}{2}b_K(u)|x-y|^2\right)\|g\|_{L^{\alpha'}(P_t^y)}.
\]
Thanks to the bound \eqref{eq:kernel-Lp-ratio}, $\rho_t\in L^\alpha(P_t^y)$,
so by H\"older's inequality the bound above extends continuously to every $g\in L^{\alpha'}(P_t^y)$ since $C_c^\infty(\R^d)$
is dense in $L^{\alpha'}(P_t^y)$.
In particular, choosing $g=\rho_t^{\alpha-1}$ in the above gives
\begin{align*}
  \|\rho_t\|_{L^\alpha(P_t^y)}^\alpha
 & \leq \exp\left(\frac{ r^\ast-1}{2}b_K(u)|x-y|^2\right)\|\rho_t^{\alpha-1}\|_{L^{\alpha'}(P_t^y)}\\
 & =\exp\left(\frac{ r^\ast-1}{2}b_K(u)|x-y|^2\right)\|\rho_t\|_{L^\alpha(P_t^y)}^{\alpha-1}.
\end{align*}
As a result,
$\|\rho_t\|_{L^\alpha(P_t^y)}\leq \exp\left(\frac{ r^\ast-1}{2}b_K(u)|x-y|^2\right)$. It follows that
\[
 D_\alpha(P_t^x\mid P_t^y)
 =\frac{\alpha}{\alpha-1}\log\|\rho_t\|_{L^\alpha(P_t^y)}
 \leq \frac{\alpha}{2}b_K(u)e^{-2(t-u)/L_*}|x-y|^2.
\]
Taking the infimum over $0<u\leq t$ proves the inequality in \eqref{eq:renyi-points}.

Finally, it remains to estimate the coefficient $c_\alpha(t)$.
It suffices to minimize the function $u\mapsto F(u):=b_K(u)e^{2u/L_*}$ on $(0,t]$. By \eqref{eq:Phi-b},
\[
 \frac{F'(u)}{F(u)}
 =\frac{2}{L_*}-
 \begin{cases}2K/(e^{2Ku}-1),&K>0,\\ 1/u,&K=0.\end{cases}
\]
Therefore the derivative of $\log F(u)$ is increasing and vanishes at
\begin{equation*}
  u_*  = \begin{cases}
    \log(1+KL_*)/(2K) & \text{ if } K>0, \\
    L_*/2 & \text{ if } K=0.
  \end{cases}
\end{equation*}
Thus the minimizer of $F(u)$ on $(0,t]$ is achieved at $\min\{t,u_*\}$. For $t\leq u_*$, $c_\alpha(t)=\alpha b_K(t)/2$. For $t\geq u_*$, substitution of the expression of $u_*$
above gives $F(u_*)=C(K,L_*)^2/L_*$, where $C(K, L)$ is defined by \eqref{eq:D}.
This proves \eqref{eq:calpha}.

\end{proof}

\begin{proof}[Proof of Corollary \ref{thm:renyi-laws}]
Thanks to \cite[Theorem 4]{altschuler2024shifted},
the estimate \eqref{eq:renyi-laws} follows directly from \eqref{eq:renyi-points}.
Additionally, if $|x-y|\leq D$ $\gamma$-almost surely, the last integral is at most $e^{(\alpha-1)c_\alpha(t)D^2}$.
Taking the infimum over all such $D$ and all couplings gives the $W_\infty$ estimate. For a coupling with $M_\kappa<\infty$, let $\theta=(\alpha-1)c_\alpha(t)/\kappa$.
When $\theta\leq1$, concavity of $v\mapsto v^\theta$ gives
\[
 \int e^{(\alpha-1)c_\alpha(t)|x-y|^2}\dd\gamma
 =\int\bigl(e^{\kappa|x-y|^2}\bigr)^\theta\dd\gamma
 \leq M_\kappa^\theta.
\]
Taking logarithms gives the claimed moment bound.
The condition $\theta\leq1$ holds for all sufficiently large $t$ by \eqref{eq:calpha}, which also gives the decay rate.
\end{proof}

\subsection{Reverse transport inequality for relative entropy}

\begin{proof}[Proof of Corollary~\ref{cor:LSI-KL}]
For every $\alpha>1$, Jensen's inequality applied
to the logarithm of the density ratio gives
\[
 H(P_t^x\mid P_t^y)\leq D_\alpha(P_t^x\mid P_t^y)
 \leq \alpha c_1(t)|x-y|^2.
\]
Letting $\alpha\downarrow1$ proves the claim for point masses.
By joint convexity of relative entropy, for each $\pi\in\Pi(\nu,\eta)$,
\[
 H(\nu P_t\mid\eta P_t)
 \leq \int H(P_t^x\mid P_t^y)\,\pi(\dd x,\dd y)
 \leq c_1(t)\int|x-y|^2\,\pi(\dd x,\dd y).
\]
Taking the infimum over couplings gives \eqref{eq:LSI-KL}. The log-Harnack inequality follows from \eqref{eq:KL-variational}
with $g=\log f$ and the bound for point masses.
\end{proof}

\section{Gaussian isoperimetric inequality and Wasserstein contraction}\label{sec:endpoint}

\subsection{From hypercontractivity to Gaussian isoperimetry}

We adapt Ledoux's semigroup argument from the proof of isoperimetric inequality
for Gaussian measures \cite[Section~4]{ledoux1994semigroup}
to the family of transition laws.
\begin{proof}[Proof of Theorem~\ref{thm:iso}]
Fix $x\in\R^d$, $t>0$, and let $\mu=P_t^x$. For $0<r\leq t$ and a Lipschitz function $0\leq g\leq1$,
applying the variance identity \eqref{eq:variance-identity} gives
\[
 P_t(g^2)(x)-P_{t-r}[(P_rg)^2](x)
 =2\int_0^r P_{t-u}|\nabla P_ug|^2(x)\dd u.
\]
By \eqref{eq:L1-gradient} and \eqref{eq:reverse-PI},
\[
 |\nabla P_ug|\leq e^{Ku}P_u|\nabla g|
 \text{ and }
 |\nabla P_ug|\leq \tfrac12\sqrt{b_K(u)},
\]
where we used $\Var_{P_u^z}(g)\leq 1/4$ for every $z$ in the second inequality.
Applying one bound to each factor in $|\nabla P_ug|^2$ yields
\begin{equation}\label{eq:last-variance}
 \begin{aligned}
 P_t(g^2)(x)-P_{t-r}[(P_rg)^2](x)
 &\leq \left(\int_0^r e^{Ku}\sqrt{b_K(u)}\dd u\right)P_t|\nabla g|(x)\\
 &=\sqrt{\Phi_K(r)}\,P_t|\nabla g|(x).
 \end{aligned}
\end{equation}

Set $a=a_\mu(E)$. If $a=0$, the claim is immediate. We may assume that $\operatorname{Per}_\mu(E)<\infty$,
so that $\mu(\overline E)=\mu(E)$ by \eqref{eq:perimeter}. By \cite[Lemma~3.5]{bobkov1997isoperimetric}, there exist Lipschitz functions
$0\leq g_n\leq1$ converging pointwise to $\mathbf1_{\overline E}$ such that
\[
 \limsup_{n\to\infty}\int|\nabla g_n|\dd\mu
 \leq \operatorname{Per}_\mu(E).
\]
For such $g_n$, we have $g_n^2\to\mathbf1_E$ in $L^1(\mu)$ and
\[
 P_{t-r}\bigl[|P_r(g_n-\mathbf1_E)|\bigr](x)
 \leq P_t|g_n-\mathbf1_E|(x)\longrightarrow0.
\]
Since $0\leq P_rg_n\leq1$, passing to the limit on the left
of \eqref{eq:last-variance} and using the above bound gives
\begin{equation}\label{eq:perimeter-variance}
 \mu(E)-P_{t-r}[(P_r\mathbf1_E)^2](x)
 \leq \sqrt{\Phi_K(r)}\,\operatorname{Per}_\mu(E).
\end{equation}
Note that the left-hand side of \eqref{eq:perimeter-variance} equals $P_{t-r}[(P_r\mathbf1_E)(P_r\mathbf1_{E^c})](x)$,
which is symmetric in $E$ and $E^c$.
Hence when deriving a lower bound for this quantity,
we may assume without loss of generality that $a= \mu(E)\leq1/2$. For $r<t$, choose the terminal exponent $\alpha^\prime = p_r=1+e^{-2r/L_*}$
in Lemma \ref{lem:hypercontractivity} so that the exponent at time $u=t-r$ is $2$.
Since
\[
 \frac{2}{p_r}-1
 =\frac{1-e^{-2r/L_*}}{1+e^{-2r/L_*}}=\tanh(r/L_*),
\]
hypercontractivity estimate \eqref{eq:Ptuf} gives
\begin{equation}\label{eq:indicator-HC}
 P_{t-r}[(P_r\mathbf1_E)^2](x)
 \leq \|\mathbf1_E\|_{L^{p_r}(\mu)}^2
 =a^{2/p_r}=a^{1+\tanh(r/L_*)}.
\end{equation}
We note that the same exponent occurs also in Ledoux's semigroup proof
of isoperimetric inequalities \cite{ledoux1994semigroup}.

To bound the left-hand side of \eqref{eq:perimeter-variance} below
by a fixed multiple of $a$, fix $s>0$ and set
\[
 \theta=\frac{\log 2}{\log(1/a)}\in(0,1],\qquad r=\min\{t,\theta s\}.
\]
If $r<t$, concavity of $\tanh$ on $[0,\infty)$ gives
\[
 \tanh(r/L_*)\log(1/a)
 \geq \theta\tanh(s/L_*)\log(1/a)=\tanh(s/L_*)\log 2.
\]
It follows from \eqref{eq:indicator-HC} that
\[
 a-P_{t-r}[(P_r\mathbf1_E)^2](x)
 \geq a\bigl(1-a^{\tanh(r/L_*)}\bigr)
 \geq a d_s,\text{ where } d_s:=1-2^{-\tanh(s/L_*)}.
\]
If $r=t$, the left-hand side equals $a(1-a)\geq a/2\geq a d_s$.
In both cases, since $\Phi_K$ is monotone increasing and convex with $\Phi_K(0)=0$,
we have $\Phi_K(r)\leq\Phi_K(\theta s)\leq \theta\Phi_K(s)$. Hence \eqref{eq:perimeter-variance}
yields $a d_s\leq\sqrt{\theta\Phi_K(s)}\,\operatorname{Per}_\mu(E)$, or equivalently,
\begin{equation}\label{eq:iso-constant}
 J(a)\leq I_s\operatorname{Per}_\mu(E),\qquad
 I_s:=\frac{\sqrt{\Phi_K(s)\log 2}}{d_s}.
\end{equation}
Since \eqref{eq:iso-constant} holds for every $s>0$,
we may minimize $I_s$ over $s>0$. In fact, Lemma~\ref{lem:iso-minimum} in Appendix~\ref{sec:iso-opt} gives
\[
 \min_{s>0} I_s\leq 3\sqrt{L_*(1+KL_*)},
\]
which proves \eqref{eq:iso}.
\end{proof}

We recall the following layer-cake formula and coarea inequality, which will be used in the proof of Corollary~\ref{cor:uniform-cheeger}.
\begin{lemma}[Layer-cake formula and coarea inequality]\label{lem:layer-cake-coarea}
Let $\mu$ be a Borel probability measure on $\R^d$. For every nonnegative measurable function $g$, the layer-cake formula gives
\[
 \int g\dd\mu=\int_0^\infty\mu(\{g>v\})\dd v.
\]
If $\mu$ has a Lebesgue density, then every bounded Lipschitz function $f$ satisfies the coarea inequality
\begin{equation}\label{eq:coarea}
 \int_\R \operatorname{Per}_\mu(\{f>v\})\dd v
 \leq \int |\nabla f|\dd\mu.
\end{equation}
\end{lemma}

\begin{proof}
For each $z\in\R^d$, we have $g(z)=\int_0^\infty\mathbf1_{\{g>v\}}(z)\dd v$. Integrating with respect to $\mu$ and applying Tonelli's theorem gives the layer-cake
formula (see Lieb and Loss \cite[Theorem~1.13]{lieb2001analysis}). Moreover, with the definition \eqref{eq:perimeter},
the coarea inequality \eqref{eq:coarea} follows directly
from Bobkov and Houdr\'e \cite[Lemma~3.2]{bobkov1997isoperimetric} (see also \cite[Theorem 8.5.1]{BGLbook}).
Here the original modulus
of the gradient $|\nabla f| = \limsup_{h\to 0}\frac{|f(x+h)-f(x)|}{|h|}$
from \cite{bobkov1997isoperimetric} agrees with the Euclidean norm
of the gradient $|\nabla f|$ $\mu$-almost everywhere by Rademacher's theorem
since $\mu$ has a Lebesgue density.
\end{proof}

\begin{proof}[Proof of Corollary~\ref{cor:uniform-cheeger}]
Fix $x\in\R^d$, $t>0$, and denote $\mu=P_t^x$.
Since $J(a)\geq a\sqrt{\log 2}$ for $0\leq a\leq1/2$,
Theorem~\ref{thm:iso} implies that for every Borel set $E$ with $\mu(E)\leq1/2$,
\[
 \mu(E)\leq L_K\operatorname{Per}_\mu(E),\qquad
 L_K:=\frac{3\sqrt{L_*(1+KL_*)}}{\sqrt{\log 2}}.
\]
If $g$ is a nonnegative bounded Lipschitz function with $\mu(\{g>0\})\leq1/2$, then $\mu(\{g>v\})\leq1/2$ for every $v\geq0$.
Applying the preceding bound to each superlevel set
and using the layer-cake formula and \eqref{eq:coarea}, we obtain
\[
 \int g\dd\mu
 =\int_0^\infty\mu(\{g>v\})\dd v
 \leq L_K\int_0^\infty\operatorname{Per}_\mu(\{g>v\})\dd v
 \leq L_K\int|\nabla g|\dd\mu.
\]

Now we adapt the proof of \cite[Proposition 8.5.2]{BGLbook}
for an $L^2$ Poincar\'e inequality (see also \cite{ledoux1994buser})
to $L^q$ Poincar\'e inequalities.
Let $f$ be bounded and Lipschitz and let $c$ be a median of $f$ under $\mu$,
so that both $\mu(\{f>c\})$ and $\mu(\{f<c\})$ are at most $1/2$.
For $1\leq q<\infty$, the functions $g_+=(f-c)_+^q$
and $g_-=(c-f)_+^q$ are bounded and Lipschitz. Applying the last inequality to each of them and adding gives
\[
 \int|f-c|^q\dd\mu
 =\int(g_++g_-)\dd\mu
 \leq L_K\int\bigl(|\nabla g_+|+|\nabla g_-|\bigr)\dd\mu.
\]
For $q=1$, the gradients of the two parts are $\mathbf1_{\{f>c\}}\nabla f$
and $-\mathbf1_{\{f<c\}}\nabla f$ almost everywhere.
Thus $\|f-c\|_{L^1(\mu)}\leq L_K\|\nabla f\|_{L^1(\mu)}$.
For $q>1$, the chain rule and H\"older's inequality yield
\[
 \|f-c\|_{L^q(\mu)}^q
 \leq qL_K\int |f-c|^{q-1}|\nabla f|\dd\mu
 \leq qL_K\|f-c\|_{L^q(\mu)}^{q-1}\|\nabla f\|_{L^q(\mu)}.
\]
Dividing by $\|f-c\|_{L^q(\mu)}^{q-1}$
in the above gives $\|f-c\|_{L^q(\mu)}\leq qL_K\|\nabla f\|_{L^q(\mu)}$
for all $1\leq q < \infty$. Finally, $|\mu f-c|\leq\|f-c\|_{L^q(\mu)}$ by Jensen's inequality. Hence
\[
 \|f-\mu f\|_{L^q(\mu)}
 \leq\|f-c\|_{L^q(\mu)}+|\mu f-c|
 \leq 2qL_K\|\nabla f\|_{L^q(\mu)}.
\]
By density this holds for every $f\in W^{1,q}(\mu)$. Since $L_K$ is independent of $x$ and $t$, this proves \eqref{eq:uniform-cheeger}.
\end{proof}

\subsection{A gradient estimate for indicator functions}

\begin{lemma}\label{lem:indicator-gradient}
Under the assumptions of Theorem~\ref{thm:Winfty},
for $0<s\leq t$ and every Borel set $E$, we have
\begin{equation}\label{eq:indicator-gradient}
 |\nabla P_t\mathbf1_E|(x)
 \leq \sqrt{2b_K(s)}\,e^{-(t-s)/L_*}J\bigl(a_{P_t^x}(E)\bigr),
\end{equation}
where the left-hand side denotes the local slope at $x$.
\end{lemma}

\begin{proof}
With a fixed $t$ and $E$, we denote $h(z)=P_t\mathbf1_E(z)$ for $z\in \R^d$.
Replacing $E$ by its complement if necessary, we may assume $h(x)\leq1/2$. If $h(x)=0$, then $h(y)=0$ for every $y$ by \eqref{eq:kernel-Lp-ratio}
and \eqref{eq:indicator-gradient} holds trivially.
Assume $h(x)\neq 0$. For every $\alpha>1$, H\"older's inequality and Theorem~\ref{thm:renyi-points} yield
\[
 \begin{aligned}
 h(y)&\leq h(x)^{1-1/\alpha}
 \exp\left(\frac{\alpha-1}{\alpha}D_\alpha(P_t^y\mid P_t^x)\right)\\
 &\leq h(x)^{1-1/\alpha}
 \exp\left(\frac{\alpha-1}{2}b_K(s)e^{-2(t-s)/L_*}|x-y|^2\right).
 \end{aligned}
\]
Consequently, taking logarithms and using $1/\alpha\leq1/(\alpha-1)$,
we obtain for every $\alpha>1$,
\[
 \log(h(y)/h(x))\leq \frac{\log(1/h(x))}{\alpha-1}
 +\frac{\alpha-1}{2}b_K(s)e^{-2(t-s)/L_*}|x-y|^2.
\]
Minimizing the right-hand side over $\alpha>1$ gives
\[
 \log(h(y)/h(x))
 \leq \sqrt{2b_K(s)\log(1/h(x))}\,e^{-(t-s)/L_*}|x-y|.
\]
Interchanging $x$ and $y$ gives the reverse bound with $h(y)$ in place of $h(x)$.
Since $h(y)\to h(x)>0$ as $y\to x$ by \eqref{eq:chi-Harnack},
dividing both inequalities by $|x-y|$ in both sides
and taking the upper limit as $y\to x$ yield
\[
|\nabla\log h|(x)
\leq \sqrt{2b_K(s)\log(1/h(x))}\,e^{-(t-s)/L_*}.
\]
The desired estimate \eqref{eq:indicator-gradient} follows from $|\nabla h(x)| = h(x) |\nabla \log h|(x)$.
\end{proof}

\subsection{The \texorpdfstring{$L^1$}{L1} gradient estimate and Wasserstein contraction}

\begin{proof}[Proof of Theorem~\ref{thm:Winfty}]
Set $s=L_*/(2(1+KL_*))$. For $t\geq s$, combining \eqref{eq:indicator-gradient}
with Theorem~\ref{thm:iso} gives
\[
 |\nabla P_t\mathbf1_E|(x)
 \leq 3\sqrt{2b_K(s)L_*(1+KL_*)}\,e^{-(t-s)/L_*}
                 \operatorname{Per}_{P_t^x}(E).
\]
Since $b_K(s)=e^{2Ks}/\Phi_K(s)$ and $\Phi_K(s)\geq2s$, we have
\[
 3\sqrt{2b_K(s)L_*(1+KL_*)}\,e^{s/L_*}
 \leq 3\sqrt{\frac{L_*(1+KL_*)}{s}}\,e^{(K+1/L_*)s}
 =3\sqrt{2e}\,(1+KL_*)\leq M_*.
\]
For a bounded Lipschitz function $f$, applying the layer-cake formula
in Lemma~\ref{lem:layer-cake-coarea} to $f-\inf f$ gives
\[
 P_tf(x)=\inf f+\int_{\inf f}^{\sup f}P_t\mathbf1_{\{f>v\}}(x)\dd v.
\]
By standard parabolic regularity, $P_t\mathbf1_E$ is continuously differentiable
for every $t>0$ and every Borel set $E$.
Moreover, applying Lemma \ref{lem:indicator-gradient} with $s=t$,
together with $J(a)\leq J(1/2)=\frac{\sqrt{\log 2}}{2}$ gives
\[
\lvert\nabla P_t\mathbf1_E\rvert\leq\sqrt{b_K(t)\log 2/2}
\]
uniformly over all Borel sets $E$. Thus, by dominated convergence and the preceding indicator estimate
with \eqref{eq:coarea}, we obtain by differentiating under the integral sign that
\begin{equation}\label{eq:integrated-indicator}
 \begin{aligned}
 |\nabla P_tf(x)|
 &\leq\int_{\inf f}^{\sup f}|\nabla P_t\mathbf1_{\{f>v\}}|(x)\dd v\\
 &\leq M_*e^{-t/L_*}\int_{\inf f}^{\sup f}
          \operatorname{Per}_{P_t^x}(\{f>v\})\dd v\\
 &\leq M_*e^{-t/L_*}P_t|\nabla f|(x).
 \end{aligned}
\end{equation}
For $0<t<s$, the same bound follows from \eqref{eq:L1-gradient}
since $e^{(K+1/L_*)t}\leq e^{1/2}\leq M_*$. This proves \eqref{eq:decaying-L1}. Hence for every $1\leq q\leq\infty$, $P_t|\nabla f|(x)\leq\|\nabla f\|_{L^q(P_t^x)}$.
Then Kuwada's duality from Proposition~\ref{prop:Kuwada} gives \eqref{eq:all-Wp}
for all conjugate exponents $p$, including $p=\infty$ when $q=1$. At $t=0$ the claim is immediate.
\end{proof}

\begin{proof}[Proof of Proposition~\ref{prop:converse-LSI}]
By Theorem~\ref{thm:Winfty}, \textup{(i)}$\Rightarrow$\textup{(ii)}. The equivalence of \textup{(ii)} and \textup{(iii)} follows
from Proposition~\ref{prop:Kuwada}.
Suppose \textup{(ii)} holds. For bounded Lipschitz $g$ with $\inf g>0$,
\textup{(ii)} and Cauchy--Schwarz imply that, for every $s\geq0$,
\[
 \frac{|\nabla P_sg|^2}{P_sg}
 \leq M^2e^{-2\lambda s}P_s\left(\frac{|\nabla g|^2}{g}\right).
\]
Fix $t>0$ and $x\in\R^d$.
Define the entropy function $\psi(z)=z\log z$ for $z>0$,
and $F(s)=P_{t-s}[\psi(P_sg)](x)$ for $0\leq s\leq t$. For $0<h\leq t-s$, the semigroup property gives
\[
 F(s)-F(s+h)
 =P_{t-s-h}\bigl[P_h\psi(P_sg)-\psi(P_hP_sg)\bigr](x).
\]
The expression in brackets is the entropy of $P_sg$
under the transition law at time $h$. Applying Lemma~\ref{lem:finite-LSI} to $\sqrt{P_sg}$,
which is bounded and Lipschitz, and using the gradient bound above, we obtain
\[
 \begin{aligned}
 F(s)-F(s+h)
 &\leq \frac{\Phi_K(h)}{2}
 P_{t-s}\left(\frac{|\nabla P_sg|^2}{P_sg}\right)(x)\\
 &\leq \frac{\Phi_K(h)}{2}M^2e^{-2\lambda s}
 P_t\left(\frac{|\nabla g|^2}{g}\right)(x).
 \end{aligned}
\]
Taking $h=t/n$ and summing over $s=0,h,\ldots,(n-1)h$ yields
\[
 \Ent_{P_t^x}(g)=F(0)-F(t)
 \leq \frac{M^2\Phi_K(h)}{2}
 \frac{1-e^{-2\lambda t}}{1-e^{-2\lambda h}}
 P_t\left(\frac{|\nabla g|^2}{g}\right)(x).
\]
Since $\Phi_K(h)/(1-e^{-2\lambda h})\to1/\lambda$ as $h\downarrow0$,
letting $n\to\infty$ gives
\[
 \Ent_{P_t^x}(g)\leq \frac{M^2(1-e^{-2\lambda t})}{2\lambda}
 P_t\left(\frac{|\nabla g|^2}{g}\right)(x).
\]
Taking $g=f^2+\varepsilon$, using $|\nabla g|^2/g\leq4|\nabla f|^2$ and letting
$\varepsilon\downarrow0$ yields \eqref{eq:converse-LSI} and proves \textup{(i)}.
\end{proof}

\section{Improved contraction rates for \texorpdfstring{$W_2$}{W2} and relative entropy}\label{sec:Wr}

\subsection{From the Poincar\'e inequality to \texorpdfstring{$W_2$}{W2} contraction}

\begin{proof}[Proof of Theorem~\ref{thm:Lq-Wr}]
Fix $t>0$, $x\in\R^d$, and a bounded Lipschitz function $f$.
Suppressing the dependence on $x$, we define
\begin{equation}\label{eq:Gq}
 G_2(u)=\Var_{P_u^x}(P_{t-u}f)
       =P_u\bigl[(P_{t-u}f-P_tf(x))^2\bigr](x),\qquad 0\leq u\leq t.
\end{equation}
Since $P_{t-u}f$ is bounded and Lipschitz by \eqref{eq:L1-gradient}, the variance identity \eqref{eq:variance-identity} and the semigroup property give
\[
 G_2(u)=2\int_0^u P_r\bigl[|\nabla P_{t-r}f|^2\bigr](x)\,\dd r.
\]
Thus $G_2$ is absolutely continuous,
and the uniform Poincar\'e inequality \eqref{eq:uniform-Lq-PI} yields,
for almost every $u\in(0,t)$,
\[
 G_2'(u)=2P_u|\nabla P_{t-u}f|^2(x)
 \geq \frac{2}{\mathcal A_2}G_2(u).
\]
Consequently, $u\mapsto e^{-2u/\mathcal A_2}G_2(u)$ is nondecreasing, so that
\[
 G_2(s)\leq e^{-2(t-s)/\mathcal A_2}G_2(t),\qquad 0<s\leq t.
\]
Applying the reverse Poincar\'e inequality \eqref{eq:reverse-PI} at time $s$
to $P_{t-s}f$ and using \eqref{eq:uniform-Lq-PI} at time $t$, we obtain
\begin{equation}\label{eq:Lq-delayed-gradient}
 \begin{aligned}
 |\nabla P_tf(x)|^2
 &\leq b_K(s)G_2(s)\\
 &\leq b_K(s)e^{-2(t-s)/\mathcal A_2}G_2(t)\\
 &\leq \mathcal A_2 b_K(s)e^{-2(t-s)/\mathcal A_2}P_t|\nabla f|^2(x).
 \end{aligned}
\end{equation}
By \eqref{eq:Phi-b}, the function $s\mapsto b_K(s)e^{2s/\mathcal A_2}$
attains its minimum at
\[
 s_2^\ast=
 \begin{cases}
  \displaystyle\frac{\log(1+K\mathcal A_2)}{2K},&K>0,\\[6pt]
  \displaystyle\frac{\mathcal A_2}{2},&K=0.
 \end{cases}
\]
At the minimizer, we have
\[
 \mathcal A_2 b_K(s_2^\ast)e^{2s_2^\ast/\mathcal A_2}
 =e^{2(K+1/\mathcal A_2)s_2^\ast}=C(K,\mathcal A_2)^2=M_2^2.
\]
For $t\geq s_2^\ast$, taking $s=s_2^\ast$ in \eqref{eq:Lq-delayed-gradient}
gives \eqref{eq:Lq-decaying-gradient}. For $0<t<s_2^\ast$, the same estimate follows from \eqref{eq:curvature-gradient}
since $e^{(K+1/\mathcal A_2)t}\leq M_2$.
Finally, Kuwada's duality in Proposition~\ref{prop:Kuwada} gives \eqref{eq:Lq-Wr}. Both estimates hold at $t=0$ since $M_2\geq1$.
\end{proof}

\subsection{Refined relative entropy bound via the \texorpdfstring{$L^2$}{L2} gradient estimate}

We first recall the next lemma from \cite[Proposition 3.2]{Wang14} showing
that the gradient bound of semigroup leads to a log-Harnack inequality,
which in turn implies a reverse transportation inequality.

\begin{lemma}\label{lem:gradient-log-Harnack}
Assume that $U$ satisfies \eqref{eq:semiconvex}.
Let $q:[0,\infty)\to(0,\infty)$ be continuous and suppose
that the Langevin diffusion semigroup $P_t$ satisfies
\begin{equation}\label{eq:q-gradient}
 |\nabla P_tg|^2\leq q(t)^2P_t|\nabla g|^2
\end{equation}
for all $t>0$ and bounded Lipschitz functions $g$. Then for $t>0$, $x,y\in\R^d$, and bounded Borel $f$ with $\inf f>0$,
\begin{equation}\label{eq:general-log-Harnack}
 P_t\log f(x)-\log P_tf(y)
 \leq\frac{|x-y|^2}{4J_q(t)},
\end{equation}
where $ J_q(t)=\int_0^t q(r)^{-2}\dd r. $
Furthermore, for all $\nu,\eta\in\cP_2(\R^d)$,
\begin{equation}\label{eq:general-entropy-cost}
 H(\nu P_t\mid\eta P_t)
 \leq\frac{W_2(\nu,\eta)^2}{4J_q(t)},
\end{equation}
In particular, for any $x,y\in \R^d$,
\begin{equation}\label{eq:general-entropy-cost2}
 H(P_t^x\mid P_t^y)
 \leq\frac{|x-y|^2}{4J_q(t)},
\end{equation}
\end{lemma}

\begin{proof}
The log-Harnack inequality \eqref{eq:general-log-Harnack} follows directly by the same argument as in \cite[Proposition 3.2]{Wang14},
with $\Phi(s) = q(s)^2$ and $\lambda(\sigma) = 2$. For any coupling $\pi$ of $\nu$ and $\eta$ and any bounded and measurable $g$,
integrating \eqref{eq:general-log-Harnack} against $\pi$ with $f=e^g$, we obtain that
\begin{align*}
 \int P_tg(x)\nu(\dd x)
 &\leq\int\log P_te^g(y)\eta(\dd y)
       +\frac1{4J_q(t)}\iint|x-y|^2\pi(\dd x,\dd y)\\
 &\leq\log\int P_te^g(y)\eta(\dd y)
       +\frac1{4J_q(t)}\iint|x-y|^2\pi(\dd x,\dd y),
\end{align*}
we have used Jensen's inequality in the last step. Taking the supremum over $g$ in the above,
using the variational formula \eqref{eq:KL-variational} for the relative entropy
and then the infimum over couplings $\pi$ in the above leads
to \eqref{eq:general-entropy-cost}.
The last estimate \eqref{eq:general-entropy-cost2} follows
by setting $\nu= \delta_x,\eta = \delta_y$.
\end{proof}

\begin{proof}[Proof of Theorem~\ref{thm:PI-KL}]
Squaring the gradient estimate \eqref{eq:Lq-decaying-gradient}
of Theorem~\ref{thm:Lq-Wr} implies that, for every bounded Lipschitz $g$ and $t>0$,
\[
 |\nabla P_tg|^2\leq C(K,\mathcal A_2)^2e^{-2t/\mathcal A_2}P_t|\nabla g|^2.
\]
Therefore the estimates \eqref{eq:log-Harnack-main}-\eqref{eq:KL-points} follow
from Lemma~\ref{lem:gradient-log-Harnack}
with $q(t)^2=C(K,\mathcal A_2)^2e^{-2t/\mathcal A_2}$ and the resulting integral
\begin{equation}\label{eq:J-alltime}
 J_q(t)=
       \frac{\mathcal A_2}{2C(K,\mathcal A_2)^2}(e^{2t/\mathcal A_2}-1).
\end{equation}
\end{proof}

\begin{remark}\label{rem:Hrefine}
Under the condition \eqref{eq:semiconvex},
the estimate \eqref{eq:q-gradient} holds with $q(t)=e^{Kt}$ thanks
to the short-time estimate \eqref{eq:curvature-gradient}.
Since the resulting $J_q(t)=1/(2b_K(t))$, we obtain
\begin{equation}\label{eq:short-entropy}
 H(\nu P_t\mid\eta P_t)
 \leq\frac{b_K(t)}2W_2(\nu,\eta)^2,\qquad t>0.
\end{equation}
The coefficient satisfies $b_K(t)/2\sim1/(4t)$ as $t\downarrow0$,
matching the quadratic example in \eqref{eq:OU-KL}.
\end{remark}

\section{Acknowledgements}
The author thanks Yair Shenfeld for insightful discussions
on the transport approach to Poincar\'e and log-Sobolev inequalities,
particularly on the use of infinite-dimensional Brownian transport maps
to establish functional inequalities on finite-dimensional Euclidean spaces,
as developed in \cite{mikulincer2024brownian}. These discussions partly inspired the construction of the reference diffusion used
to prove the uniform functional inequalities in this paper.
The author also thanks Ivan Casas-Rocha for helpful discussions
on Wasserstein contraction of the Langevin semigroup. The author gratefully acknowledges support from NSF CAREER Award DMS-2442463
and NSF Award DMS-2601676.

\appendix

\section{Optimizing the Poincar\'e and log-Sobolev constants}\label{sec:pconsts}
Recall the bound $A_2(\delta)$ on the square root of the Poincar\'e constant defined by \eqref{eq:Lq-PI-constantq}
and the log-Sobolev constant $L_\ast(\delta)$ defined as follows
 \begin{equation}\label{eq:lstar}
  L_*(\delta)=3\Phi_K(\delta+h(\delta))
 +\bigl(1+b_K(\delta)R^2
       +\min\{8b_K(\delta),m\}D_0^2\bigr)A_2(\delta)^2.
 \end{equation}
where $h(\delta)=(2m)^{-1}\log_+(8b_K(\delta)/m)$ as in \eqref{eq:constants-s}.

\begin{lemma}\label{lem:Aq}
Fix $R>0$. Then
 \[
\inf_{\delta > 0}A_2(\delta) \leq \begin{cases}
  \left(\frac1{\sqrt K}+\frac1{\sqrt m}\right) \left(R\sqrt{K(1+K/m)}+1\right) \exp\Big(\frac{K(1+K/m)R^2}{2}+\frac12\Big). & \text{ if } K>0,\\
  \sqrt e
             \left(R+\frac1{\sqrt m}\right) & \text{ if } K=0.
\end{cases}
\]
\end{lemma}
\begin{proof}
First assume $K>0$.
Using the bound that $\Phi_K(\delta) \leq \frac{e^{2K\delta}}{K}$ and letting
  \[
  \alpha = KD_0^2,
  \]
we obtain that
\[
A_2(\delta)\leq
\overline A_2(\delta)
:=\left(\frac1{\sqrt K}+\frac1{\sqrt m}\right)
\exp\left[
K\delta+\frac{\alpha}{2(1-e^{-2K\delta})}
\right].
\]
The minimizer of $\overline A_2(\delta)$ is attained at
\begin{equation}\label{eq:deltastar}
\delta_\ast =  \frac{1}{K}\arcsinh
\left(\frac{\sqrt{\alpha}}{2}\right).
\end{equation}
With this choice, we have the explicit bound
\[
A_2(\delta_\ast)\leq
\left(\frac1{\sqrt K}+\frac1{\sqrt m}\right)
\exp\left[
\arcsinh\left(\frac{\sqrt\alpha}{2}\right)
+\frac{\alpha+\sqrt{\alpha^2+4\alpha}}4
\right].
\]
Using the simple fact that $\arcsinh(x) \leq \log(2x+1)$ for $x>0$, we can further simplify the bound to
\begin{equation}\label{eq:Aqopt}
\begin{aligned}
A_2(\delta_\ast) &\leq \left(\frac1{\sqrt K}+\frac1{\sqrt m}\right) (\sqrt\alpha+1) e^{\frac{\alpha+1}{2}} \\
& \leq \left(\frac1{\sqrt K}+\frac1{\sqrt m}\right) \left(R\sqrt{K(1+K/m)}+1\right) \exp\Big(\frac{K(1+K/m)R^2}{2}+\frac12\Big).
\end{aligned}
\end{equation}

When $K=0$, we have $D_0^2=R^2$, $b_0(\delta)=1/(2\delta)$,
and $\Phi_0(\delta)=2\delta$. Thus
\[
 A_2(\delta)=
 \exp\left(\frac{R^2}{4\delta}\right)
 \left(\sqrt{2\delta}+\frac1{\sqrt m}\right).
\]
The explicit choice $\delta=R^2/2$ gives
\begin{equation}\label{eq:Aqopt-K0}
 A_2(R^2/2)\leq\sqrt e
             \left(R+\frac1{\sqrt m}\right).
\end{equation}
This finishes the proof of the lemma.
\end{proof}

\begin{lemma}\label{lem:Lstar}
Fix $R>0$. For $K>0$, set
\[
 \delta_* =\frac1K\arcsinh\left(
             \frac{R\sqrt{K(1+K/m)}}2\right).
\]
Then the log-Sobolev constant defined in \eqref{eq:lstar} satisfies
\begin{equation}\label{eq:Lstaropt}
\begin{aligned}
 \inf_{\delta>0}L_*(\delta)
 &\leq L_*(\delta_*)\\
 &\leq \frac3K\Biggl[\bigl(2+K(1+K/m)R^2\bigr)\\
 &\qquad\times\max\left\{1,\frac{8K}{m}
                 +\frac{8}{(K+m)R^2}\right\}^{K/m}-1\Biggr]\\
 &\quad+\bigl(2+(2K+m)R^2\bigr)
      \left(\frac1{\sqrt K}+\frac1{\sqrt m}\right)^2\\
 &\qquad\times\left(1+R\sqrt{K(1+K/m)}\right)^2
       \exp\left(K(1+K/m)R^2+1\right).
\end{aligned}
\end{equation}
For $K=0$, the choice $\delta = \widehat\delta=\max\{R^2/2,4/m\}$ gives
\[
 \inf_{\delta>0}L_*(\delta)
 \leq L_*(\widehat\delta)
 \leq 3\left(R^2+\frac8m\right)
     +10e
       \left(\sqrt{R^2+\frac8m}+\frac1{\sqrt m}\right)^2.
\]
In particular, for $K=0$, $\inf_{\delta>0}L_*(\delta)$
is bounded by a universal constant times $R^2+m^{-1}$.
\end{lemma}
\begin{proof}
For $K>0$, choose $\delta_*$ as in the statement and set
\[
 \alpha=KD_0^2=K(1+K/m)R^2,\qquad
 T=\frac{\alpha+\sqrt{\alpha^2+4\alpha}}2,\qquad
 h_*=h(\delta_*).
\]
As in Lemma~\ref{lem:Aq}, direct calculations give
\[
 e^{2K\delta_*}=1+T,\qquad
 \Phi_K(\delta_*)=\frac{T}{K},\qquad
 b_K(\delta_*)D_0^2=T.
\]
The additional time $h_*$ contributes the factor
\[
 e^{2Kh_*}
 =\max\left\{1,\frac{8T}{mD_0^2}\right\}^{K/m},
 \qquad
 \Phi_K(\delta_*+h_*)
 =\frac{(1+T)\max\{1,8T/(mD_0^2)\}^{K/m}-1}{K}.
\]
Inserting these identities into \eqref{eq:lstar} yields
\begin{equation}\label{eq:LSI-explicit-choice}
\begin{aligned}
 L_*(\delta_*)
 &=\frac3K\left[(1+T)
       \max\left\{1,\frac{8T}{mD_0^2}\right\}^{K/m}-1\right]\\
 &\quad+
   \left(1+\frac{T}{1+K/m}+\min\{8T,mD_0^2\}\right)e^T
   \left(\sqrt{\frac{T}{K}}+\sqrt{\frac{1+T}{m}}\right)^2.
\end{aligned}
\end{equation}
Since $\sqrt{\alpha^2+4\alpha}\leq\alpha+2$,
we have $T\leq\alpha+1$ and $1+T\leq\alpha+2$. Consequently,
\[
 \frac{8T}{mD_0^2}
 \leq \frac{8K}{m}+\frac{8}{(K+m)R^2},
\]
which bounds the first term in \eqref{eq:LSI-explicit-choice}
by the first term on the right-hand side of \eqref{eq:Lstaropt}.
Moreover,
\begin{align*}
 1+\frac{T}{1+K/m}+\min\{8T,mD_0^2\}
 &\leq 1+\frac{\alpha+1}{1+K/m}+mD_0^2\\
 &=1+\frac{m}{K+m}+(2K+m)R^2\\
 &\leq 2+(2K+m)R^2.
\end{align*}
Finally, \eqref{eq:Aqopt} gives
\[
 A_2(\delta_*)^2
 \leq
      \left(\frac1{\sqrt K}+\frac1{\sqrt m}\right)^2
      \left(1+R\sqrt{K(1+K/m)}\right)^2
      \exp\left(K(1+K/m)R^2+1\right).
\]
Combining these estimates proves \eqref{eq:Lstaropt}.

For $K=0$, we have $D_0^2=R^2$. At $\delta = \widehat\delta=\max\{R^2/2,4/m\}$,
we have $b_0(\widehat\delta)\leq m/8$ and hence $h(\widehat\delta)=0$. Also,
\[
 2\widehat\delta\leq R^2+\frac8m,\qquad
 b_0(\widehat\delta)R^2\leq1,\qquad
 1+b_0(\widehat\delta)R^2
       +8b_0(\widehat\delta)R^2\leq10.
\]
Thus
\[
 A_2(\widehat\delta)^2
 \leq e
       \left(\sqrt{R^2+\frac8m}+\frac1{\sqrt m}\right)^2,
\]
and \eqref{eq:lstar} gives the asserted bound for $L_*(\widehat\delta)$.
\end{proof}

\section{Optimizing the isoperimetric bound}\label{sec:iso-opt}

Recall from \eqref{eq:iso-constant} that for $K\geq0$ and $L_*>0$,
\[
 I_s=\frac{\sqrt{\Phi_K(s)\log 2}}{1-2^{-\tanh(s/L_*)}},
 \qquad s>0.
\]
\begin{lemma}\label{lem:iso-minimum}
Let $c=\log 2$ and $F(w)=\bigl(\int_0^1 e^{2wz}\dd z\bigr)^{1/2}$ for $w\geq0$. Define
\[
 w_0:=\operatorname*{arg\,min}_{w>0}\sqrt{\frac{2}{cw}}\,F(w),
 \qquad
 C_0:=\sqrt{\frac{2}{cw_0}}\,F(w_0)
     =\frac{\sqrt{e^{2w_0}-1}}{w_0\sqrt c}.
\]
Then $C_0<3$. The minimizer $w_0$ is unique and satisfies $w_0=1-e^{-2w_0}$. The function $s\mapsto I_s$ has a unique minimizer $s_*>0$, and
\begin{equation}\label{eq:iso-minimum}
 \min_{s>0} I_s \leq C_0\sqrt{L_*(1+KL_*)}.
\end{equation}
\end{lemma}

\begin{proof}
Define functions
\[
H(w)=\sqrt{2/(cw)}\,F(w) \text { and } R(w)=\frac{w}{1-e^{-2w}} \text{ for } w>0.
\]
We also set $R(0)=1/2$ for $w=0$. Since $e^{2w}>1+2w$ for $w>0$, $R$ increases strictly from $1/2$ to $\infty$. Moreover, since $H'(w)/H(w)=(R(w)-1)/w$, the unique minimizer of $H$
is the positive solution of $R(w_0)=1$, or equivalently $w_0=1-e^{-2w_0}$. Evaluating $H$ at $\frac12\log 5$ gives
\[
 C_0^2=H(w_0)^2\leq H\bigl(\tfrac12\log 5\bigr)^2
 =\frac{16}{\log 2\,(\log 5)^2}<9.
\]
Set $u=s/L_*$ and $v=Ks$.
Taking a logarithm of $I_s$ and then differentiating in $s$ gives
\[
 \frac{sI_s'}{I_s} =\frac{s\Phi_K'(s)}{2\Phi_K(s)}
   -\frac{cu}{\cosh^2 u\,(e^{c\tanh u}-1)} 
 = R(v)-\frac{2u}{\sinh(2u)}\frac{c\tanh u}{e^{c\tanh u}-1}.
\]
The two factors in the product are positive and strictly decreasing in $u$,
since $\sinh z/z$ and $(e^z-1)/z$ increase strictly for $z>0$.
Their product decreases from $1$ to $0$,
whereas $R(Ks)$ is nondecreasing and starts at $1/2$. Thus $I_s'$ changes sign exactly once, from negative to positive, even when $K=0$.

Define the function $G(u)=cu/(1-e^{-c\tanh u})$. Since $\Phi_K(s)=2sF(v)^2$, we have
\begin{equation}\label{eq:IGF}
   \frac{I_s}{\sqrt{L_*(1+KL_*)}}
 =\sqrt{\frac{2}{c(u+v)}}\,G(u)F(v).
\end{equation}
We claim that
\begin{equation}\label{eq:GF}
  G(u)\leq F(u) \text{ for } u>0.
\end{equation}
Then the bound \eqref{eq:iso-minimum} follows directly from \eqref{eq:GF}.
In fact, applying the H\"older inequality
to $F(w)=\bigl(\int_0^1 e^{2wz}\dd z\bigr)^{1/2}$, we have
\[
F(u)\leq F(u+v)^{\frac{u}{u+v}},
\qquad
F(v)\leq F(u+v)^{\frac{v}{u+v}}.
\]
Therefore $G(u) F(v) \leq F(u) F(v) \leq F(w)$ for $w=u+v$. Thus it follows from \eqref{eq:IGF} that $I_s/\sqrt{L_*(1+KL_*)}\leq H(w)$
for every $s>0$. Since $w=(K+1/L_*)s$ ranges over $(0,\infty)$ as $s$ does, we conclude that
\[
 \frac{\min_{s>0}I_s}{\sqrt{L_*(1+KL_*)}}
 \leq \min_{w>0}H(w)=H(w_0)=C_0.
\]
It remains to show \eqref{eq:GF}.
First note that $\coth w\leq 1/w+w/3$ for $w>0$. In fact, the function
\[
f(w)=\left(1+\frac{w^2}{3}\right)\sinh w-w\cosh w, \qquad w\geq 0.
\]
is monotone increasing since its derivative
\[
f'(w)=\frac{w}{3}\bigl(w\cosh w-\sinh w\bigr)\geq 0 \text{ for all } w>0.
\]
As a result, $f(w) \geq f(0) =0$. Dividing by $w\sinh w>0$ yields $\coth w\leq 1/w+w/3$. Applying this bound twice and using $\tanh u \leq u$ for $u>0$ gives
\begin{equation}\label{eq:bdGu}
 \begin{aligned}
 G(u)  &= \frac{cu}{1-e^{-c\tanh u}}\\
 &=\frac{cu}{2}\left(1+\coth\left(\frac{c\tanh u}{2}\right)\right)\\
 &\leq u\coth u+\frac{cu}{2}+\frac{c^2u\tanh u}{12}\\
 &\leq 1+\frac{cu}{2}+\left(\frac13+\frac{c^2}{12}\right)u^2\\
 &\leq 1+7u/20+3u^2/8,
 \end{aligned}
\end{equation}
where the last inequality follows from $c<7/10$ and $c^2<1/2$. On the other hand, since by Taylor series of $\sinh u$,
\[
\frac{\sinh u}{u}
\geq 1+\frac{u^2}{6}+\frac{u^4}{120}
\geq\left(1+\frac{u^2}{12}\right)^2,
\]
we obtain again using Taylor expansion that
\begin{equation}\label{eq:bdFu}
\begin{aligned}
F(u)
&=e^{u/2}\sqrt{\frac{\sinh u}{u}}\\
&\geq e^{u/2}\left(1+\frac{u^2}{12}\right)\\
&\geq 1+\frac u2+\frac{5u^2}{24}+\frac{u^3}{16}\\
&\geq 1+\frac{7u}{20}+\frac{3u^2}{8},
\end{aligned}
\end{equation}
where the last inequality follows from
\[
\frac3{20}-\frac u6+\frac{u^2}{16}
=\frac1{16}\left(u-\frac43\right)^2+\frac7{180}>0.
\]
Combining \eqref{eq:bdGu} and \eqref{eq:bdFu} yields \eqref{eq:GF}
and hence completes the proof of the lemma.
\end{proof}

\bibliographystyle{plain}
\bibliography{entropy_contraction}
\end{document}